\documentclass[11pt,a4paper]{article}

\usepackage[margin=1in,top=.83in,bottom=.83in]{geometry}

\usepackage[T1]{fontenc}
\usepackage[utf8]{inputenc}
\usepackage{lmodern}

\usepackage{amsmath,amssymb,amsthm,mathtools}
\usepackage{microtype,graphicx,xcolor,float,enumitem}
\usepackage{tikz}
\usepackage[font=small,labelsep=period,skip=6pt]{caption}
\usepackage[colorlinks=true,linkcolor=blue!50!black,citecolor=blue!50!black,urlcolor=blue!50!black]{hyperref}
\newtheorem{theorem}{Theorem}[section]
\newtheorem{lemma}[theorem]{Lemma}
\newtheorem{fact}[theorem]{Fact}
\newtheorem{corollary}[theorem]{Corollary}
\newtheorem*{repeated}{Theorem~\repeatednumber}
\newenvironment{again}[1]{\def\repeatednumber{#1}\begin{repeated}}{\end{repeated}}
\theoremstyle{definition}
\newtheorem{definition}[theorem]{Definition}
\newcommand{\doi}[1]{\href{https://doi.org/#1}{\nolinkurl{https://doi.org/#1}}}
\makeatletter\@secpenalty=0 \makeatother
\ifdefined\pdfinfoomitdate\pdfinfoomitdate=1\fi
\ifdefined\pdftrailerid\pdftrailerid{}\fi
\hypersetup{
  pdftitle={Counting Contacts in Connected Partitions of Graphs},
  pdfauthor={Wojciech Wawrzyniak},
  pdfkeywords={Planar graph, vertex degree, connected partition, graph minor, extremal graph theory}}
\definecolor{partA}{RGB}{160,200,228}
\definecolor{partB}{RGB}{250,205,145}
\definecolor{partC}{RGB}{178,220,170}
\definecolor{partD}{RGB}{214,198,230}
\definecolor{partE}{RGB}{208,208,208}
\usetikzlibrary{calc,decorations.pathmorphing}
\tikzset{
  every picture/.style={line cap=round,line join=round},
  num/.style={circle,draw=black,line width=.5pt,inner sep=0pt,minimum size=4.6mm,font=\footnotesize,fill=white},
  dot/.style={circle,draw=black,line width=.5pt,inner sep=0pt,minimum size=2mm,fill=white},
  sq/.style={rectangle,draw=black,line width=.5pt,inner sep=0pt,minimum size=2mm,fill=partB},
  ed/.style={draw=black!60,line width=.5pt},
  tree/.style={draw=black,line width=1.5pt},
  newedge/.style={draw=green!45!black,line width=1.1pt},
  wave/.style={draw=green!45!black,line width=1.1pt,decorate,decoration={snake,amplitude=.6mm,segment length=2mm}},
  hull/.style={line width=8.6mm,draw=#1!45},
  lab/.style={font=\small,inner sep=1.5pt},
  subcap/.style={font=\small}}
\title{Counting Contacts in Connected Partitions of Graphs}
\author{Wojciech Wawrzyniak\\[2pt]
  \normalsize Faculty of Mathematics and Computer Science, Adam Mickiewicz University\\
  \normalsize Uniwersytetu Pozna\'nskiego 4, 61-614 Pozna\'n, Poland\\
  \normalsize Corresponding author: \texttt{wwawrzy@amu.edu.pl}}
\date{}

\begin{document}

\maketitle
\begin{abstract}
In 1966, Bowen found the maximum sum of the degrees of~$m$ vertices in a planar graph on~$q$ vertices. In 1991, Erd\H{o}s and Griggs asked how many vertices of such a graph can have degree at least~$r$, and the answer is known for all large~$q$.

We solve both problems in a more general setting, where the vertices of a planar graph are divided into~$q$ connected parts. A vertex has a contact with another part if it has a neighbor in this part, and we count contacts instead of neighbors. If every part is a single vertex, then the number of contacts of a vertex is its degree. For all~$m,q\ge3$, we find the maximum total number of contacts of~$m$ vertices. For~$m\le q$, it is Bowen's maximum, and for~$m\ge q$, it is~$2m+4q-12$. For each fixed~$r\ge3$ and all large~$q$, we also find the maximum number of vertices with at least~$r$ contacts. For~$r\ge6$, it is the same as for degrees, but for~$r\le5$, it increases from~$q$ to~$\lfloor(4q-12)/(r-2)\rfloor$. For every proper minor-closed class of graphs, we find the smallest integer~$s\ge0$ such that any~$m$ vertices have at most~$sm+O(q)$ contacts in total. For graphs without a~$K_t$ minor and~$t\ge3$, it is~$t-3$, although their average degree can be of order~$t\sqrt{\log t}$.
\end{abstract}



\section{Introduction}\label{sec:intro}

In 1966, Bowen~\cite{Bowen1966} found the maximum sum of the degrees of~$m$ vertices in a planar graph on~$q$ vertices. In 1991, Erd\H{o}s and Griggs asked how many vertices of degree at least~$r$ such a graph can have~\cite{JaoWest2012}. For all sufficiently large~$q$, the answer for~$r\le6$ follows from results of Gr\"unbaum and Motzkin~\cite{GrunbaumMotzkin1963}, West and Will~\cite{WestWill1993} found it for~$r\ge12$, and Griggs and Lin~\cite{GriggsLin1995} found it for~$7\le r\le11$. Erd\H{o}s and Vince asked about the sum of all degrees that are at least~$r$. West and Will~\cite{WestWill1993} found its maximum for~$r\ge12$, and Griggs and Lin~\cite{GriggsLin1997} found it for every~$r$ and all large~$q$. Related questions about vertex degrees were studied in~\cite{CaroEtAl2026,JaoWest2012}.

In this paper, we ask the same questions for connected parts instead of vertices. We divide the vertices of a planar graph into~$q$ connected parts and say that a vertex has a contact with another part if it has a neighbor in this part. How many contacts can~$m$ vertices have in total, and how many vertices can have at least~$r$ contacts? If every part is a single vertex, then the contacts of a vertex correspond to its neighbors, so we obtain the two questions about degrees. In general, however, a part can contain many vertices, and several of them can have many contacts. We therefore cannot simply contract each part to a vertex and use the known bounds for degrees.

We answer the first question for all~$m,q\ge3$ and the second one for every fixed~$r\ge3$ and all large~$q$. For~$m\le q$ vertices, the maximum total number of contacts is the same as for degrees, no matter how large the parts are. The maximum number of vertices with at least~$r$ contacts is also the same as for degrees if~$r\ge6$, but for~$r\le5$, larger parts increase it. For every class of graphs that is closed under taking minors and does not contain all graphs, we also find the smallest integer~$s\ge0$ such that any~$m$ vertices have at most~$sm+O(q)$ contacts in total. Our questions come from our earlier work on dominating sets in planar graphs~\cite{Wawrzyniak2026v1}, where we proved a special case of the first bound.

Our proofs use standard facts about planar graphs and minors and the known results on degrees. All graphs are finite, undirected, and simple, so we remove loops and multiple edges after a contraction. For a vertex~$v$, we write~$N[v]$ for the set that consists of~$v$ and its neighbors.

\begin{definition}\label{def:contact}
A \textbf{connected partition} of a graph~$G$ is a partition of its vertex set into nonempty parts that induce connected subgraphs. A vertex~$x$ has a \textbf{contact} with a part~$P$ if~$x$ lies outside~$P$ and has a neighbor in~$P$. We write~$k_x$ for the number of contacts of~$x$. For a set~$X$ of vertices of~$G$, we write~$k_G(X)=\sum_{x\in X}k_x$ for the total number of contacts of these vertices.
\end{definition}

\begin{figure}[!ht]
\centering
\begin{tikzpicture}[x=9.5mm,y=9.5mm]
 \begin{scope}
  \draw[hull=partA] (1,0)--(6,0);
  \foreach \i in {1,...,6} \coordinate (x\i) at (\i,0);
  \coordinate (n) at (3.5,1.45); \coordinate (s) at (3.5,-1.45);
  \foreach \i in {1,...,6} \draw[ed] (n)--(x\i)--(s);
  \draw[tree] (x1)--(x6);
  \foreach \i in {1,...,6} \node[num,fill=partA] at (x\i) {2};
  \node[num,fill=partC] at (n) {1};
  \node[num,fill=partB] at (s) {1};
  \node[subcap,anchor=east] at (.3,0) {a)};
 \end{scope}
 \begin{scope}[xshift=78mm]
  \draw[hull=partA] (1,0)--(2,0);
  \draw[hull=partD] (3,0)--(4,0);
  \draw[hull=partE] (5,0)--(6,0);
  \foreach \i in {1,...,6} \coordinate (x\i) at (\i,0);
  \coordinate (n) at (3.5,1.45); \coordinate (s) at (3.5,-1.45);
  \foreach \i in {1,...,6} \draw[ed] (n)--(x\i)--(s);
  \draw[ed] (x2)--(x3) (x4)--(x5);
  \draw[tree] (x1)--(x2) (x3)--(x4) (x5)--(x6);
  \node[num,fill=partA] at (x1) {2}; \node[num,fill=partA] at (x2) {3};
  \node[num,fill=partD] at (x3) {3}; \node[num,fill=partD] at (x4) {3};
  \node[num,fill=partE] at (x5) {3}; \node[num,fill=partE] at (x6) {2};
  \node[num,fill=partC] at (n) {3};
  \node[num,fill=partB] at (s) {3};
  \node[subcap,anchor=east] at (.3,0) {b)};
 \end{scope}
\end{tikzpicture}
\caption{Two connected partitions. The number at a vertex~$x$ is~$k_x$. The code of all figures was written with AI tools, see the declaration at the end.}\label{fig:partitions}
\end{figure}
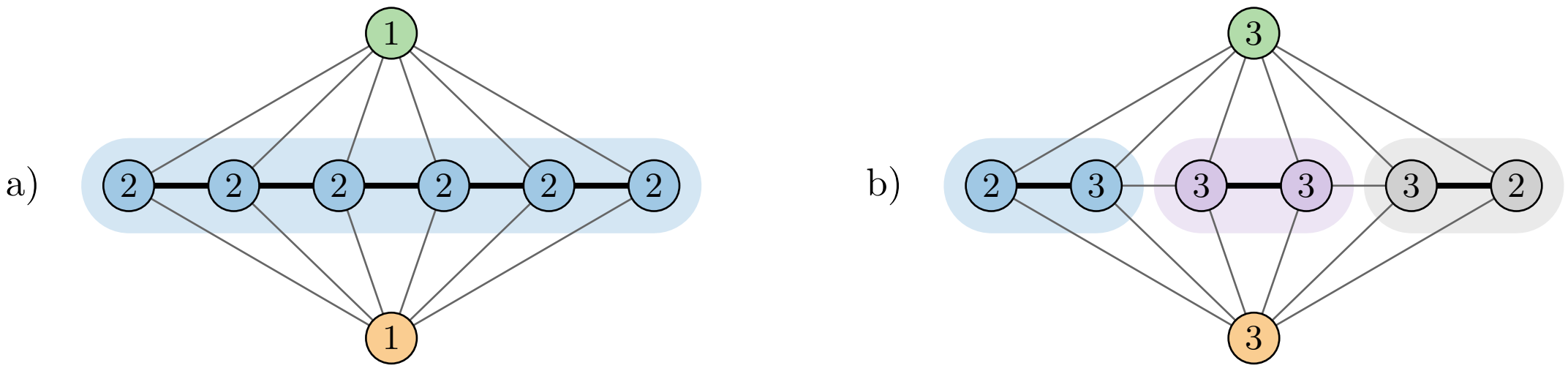

In the usual terminology~\cite{Diestel2017}, a vertex that has a contact with~$P$ is a neighbor of the set~$P$. We speak of contacts, because we count parts and not vertices. The numbers~$k_x$ are also used in graph partitioning~\cite{BulucEtAl2016}, where the vertices of a graph are distributed among processors. There, $k_x$~measures the communication that~$x$ causes, and if all vertices have weight one, then the total number of contacts of all vertices is called the total communication volume. If every part is a single vertex, then~$k_x$ is the degree of~$x$. In general, a part counts at most once, even if it contains several neighbors of~$x$. A large part, however, can contain many vertices with the same contacts. In Figure~\ref{fig:partitions}a), a path is one part, and the two vertices adjacent to the whole path are the other parts. All vertices of the path have two contacts, no matter how long it is. In Figure~\ref{fig:partitions}b), the same path is divided into three parts. Its two ends still have two contacts. All vertices between them now have a neighbor in another part of the path, so they have three contacts. The two vertices outside the path are adjacent to all three parts of the path, so they also have three contacts. Together, six vertices have three contacts, although there are only five parts.

Our first theorem gives the maximum total number of contacts of~$m$ vertices. Since a part can have many vertices, $m$~can be larger than~$q$.

\begin{theorem}\label{thm:sums}
Let~$m,q\ge3$ be integers. The maximum total number of contacts of~$m$ vertices in a planar graph with a connected partition into~$q$ parts is
\begin{equation*}
 \min\{2m+4q-12,\;3m+3q-12,\;6m+2q-16\}\,.
\end{equation*}
\end{theorem}

If~$m\le q$, then we can leave out~$2m+4q-12$, because it is at least~$3m+3q-12$. What remains is Bowen's formula for degrees~\cite{Bowen1966}. This means that the maximum does not increase, no matter how large the parts are. For~$m>q$, which is not possible for degrees, the minimum is~$2m+4q-12$, and each vertex beyond the first~$q$ increases the maximum only by two. In particular, if a planar graph~$G$ has a connected partition into~$q\ge3$ parts, then its vertices have at most~$2|V(G)|+4q-12$ contacts in total, which is a bound on the total communication volume. If the number of parts is small compared with~$|V(G)|$, then the average number of contacts is at most slightly above two, although the average degree can be almost six. Theorem~\ref{thm:sums} also has a consequence for vertices with many contacts. Let~$r\ge12$ be an integer. We add up only the numbers of contacts that are at least~$r$. The maximum of this sum is the same as for degrees (Corollary~\ref{cor:large}).

Arbitrarily many vertices can have two contacts, as in Figure~\ref{fig:partitions}a). Our second theorem counts the vertices with more contacts.

\begin{theorem}\label{thm:counts}
Let~$r\ge3$ be a fixed integer. For all sufficiently large~$q$, the maximum number of vertices with at least~$r$ contacts in a planar graph with a connected partition into~$q$ parts is
\begin{equation}\label{eq:values}
 \begin{cases}
  \lfloor(4q-12)/(r-2)\rfloor & \text{if }r\le5\,,\\
  2\lfloor q/2\rfloor-4 & \text{if }r=6\,,\\
  \lfloor(3q-12)/(r-3)\rfloor & \text{if }7\le r\le10\,,\\
  \lfloor(3q-18)/8\rfloor & \text{if }r=11\,,\\
  \lfloor(2q-16)/(r-6)\rfloor & \text{if }r\ge12\,.
 \end{cases}
\end{equation}
\end{theorem}

For~$r\ge6$, this is also the maximum number of vertices of degree at least~$r$ in a planar graph on~$q$ vertices~\cite{GriggsLin1995,GrunbaumMotzkin1963,WestWill1993}, so larger parts do not increase the maximum. For~$r\le5$, they do. The bound~$2m+4q-12$ then allows more than~$q$ vertices, and a large part can contain several of them. For all large~$q$, there is a planar graph on~$q$ vertices in which every vertex has degree at least five~\cite{GrunbaumMotzkin1963}, so the maximum for degrees is~$q$. For contacts, we obtain about~$4q$, $2q$, and~$4q/3$ vertices for~$r=3$, $r=4$, and~$r=5$, and we reach these numbers with parts that induce paths.

All upper bounds in Theorem~\ref{thm:counts} follow from Theorem~\ref{thm:sums}, except for~$r=11$ and for~$r=6$ if~$q$ is odd. These two cases need separate bounds. For~$r=6$ and odd~$q$, Theorem~\ref{thm:sums} allows one vertex more than the maximum, and we show that this would give a planar graph on~$q$ vertices that cannot exist by a theorem of Gr\"unbaum and Motzkin~\cite{GrunbaumMotzkin1963}.

In our earlier work~\cite{Wawrzyniak2026v1}, we used contacts to find small dominating sets in planar graphs. A \textbf{dominating set} of a graph is a set of vertices such that every vertex outside this set has a neighbor in it. We take a smallest dominating set, which has~$q$ vertices, and every other vertex joins one of its neighbors in this set. This gives a connected partition into~$q$ parts. In~\cite{Wawrzyniak2026v1}, we proved that if~$q\ge3$, then any~$m$ vertices outside the dominating set have at most~$2m+4q-12$ contacts in total. Theorem~\ref{thm:sums} extends this bound to all connected partitions and to any~$m\ge3$ vertices, and its proof is shorter.

With the bound from~\cite{Wawrzyniak2026v1} and new parameters, we improved a known algorithm. For every fixed~$\varepsilon>0$, the deterministic algorithm of Heydt et al.~\cite{HeydtEtAl2025} finds a dominating set of size at most~$(11+\varepsilon)q$ in a constant number of rounds of the LOCAL model of distributed computing. In~\cite{Wawrzyniak2026v1}, we kept its three phases, but we changed a threshold in the first phase from three to six and adapted the other parameters. By the bound on contacts, the first two phases then contribute only one instead of four to the factor, so the factor becomes~$8+\varepsilon$. Later, Amiri and Siebertz~\cite{AmiriSiebertz2026} and, independently, Picavet~\cite{Picavet2026} obtained the factor~$7+\varepsilon$ with other methods and also studied many other classes of graphs. In our joint paper with Amiri and Siebertz~\cite{AmiriSiebertzWawrzyniak2026}, we then reached the factor seven, which is the best possible for such algorithms~\cite{HilkeLenzenSuomela2014}.

If we want to use contacts for other classes of graphs, then we have to know which number replaces two as the coefficient of~$m$ in the bound~$2m+4q-12$. Our third theorem answers this question for every class that is closed under taking minors, for example for graphs without a~$K_t$ minor. It says that it is enough to look at two simple families of graphs. The first one consists of the complete bipartite graphs~$K_{j,n}$. The second one consists of the graphs~$I_j\vee P_n$, which have~$j$ independent vertices, a path on~$n$ vertices, and all edges between them.

\begin{theorem}\label{thm:closed}
Let~$\mathcal G$ be a class of graphs that is closed under taking minors, and let~$s\ge0$ be an integer. The following three statements are equivalent.
\begin{enumerate}[label=\alph*),leftmargin=2em,itemsep=2pt,topsep=3pt]
\item There is a constant~$c$ such that in every graph from~$\mathcal G$ with a connected partition into~$q$ parts, any~$m$ vertices have at most~$sm+cq$ contacts in total.
\item There is a constant~$c$ such that in every graph from~$\mathcal G$ with a connected partition into~$q$ parts, at most~$cq$ vertices have more than~$s$ contacts.
\item There is an integer~$n\ge1$ such that~$\mathcal G$ contains neither~$K_{s+2,n}$ nor~$I_{s+1}\vee P_n$.
\end{enumerate}
\end{theorem}

Statement~a) corresponds to Theorem~\ref{thm:sums} and b)~to Theorem~\ref{thm:counts}. Statement~c) is easy to check, so we use it to find the smallest~$s$. For planar graphs, it is two, and for graphs without a~$K_t$ minor, where~$t\ge3$, it is~$t-3$ (Corollary~\ref{cor:smallest}). Therefore, if the number of parts is small compared with the number of vertices, then the average number of contacts in a graph without a~$K_t$ minor is at most slightly above~$t-3$, although the average degree can be of order~$t\sqrt{\log t}$~\cite{Kostochka1984,Thomason1984}.

The same two families of graphs appear in a theorem on graph coloring. The \textbf{clustered list chromatic number} of a class of graphs is the smallest integer~$t$ for which there is a constant~$C$ with the following property. If every vertex of a graph from the class has a list of at least~$t$ colors, then we can give each vertex a color from its list so that every connected subgraph in one color has at most~$C$ vertices.

\begin{theorem}[Dvo\v{r}\'ak and Norin~\cite{DvorakNorin2017}]\label{thm:coloring}
Let~$\mathcal G$ be a class of graphs that is closed under taking minors and has bounded treewidth, and let~$t\ge1$ be an integer. The clustered list chromatic number of~$\mathcal G$ is at most~$t$ if and only if there is an integer~$n\ge1$ such that~$\mathcal G$ contains neither~$K_{t,n}$ nor~$I_{t-1}\vee P_n$.
\end{theorem}

For~$t=s+2$, the condition on~$n$ is statement~c) in Theorem~\ref{thm:closed}. Therefore, for a class of bounded treewidth, a)~and~b) hold if and only if its clustered list chromatic number is at most~$s+2$. In Theorem~\ref{thm:closed}, we do not assume that the treewidth is bounded. A conjecture of Dvo\v{r}\'ak and Norin~\cite{DvorakNorin2017} would imply that Theorem~\ref{thm:coloring} is also true without this assumption.

\section{Sums of contacts}\label{sec:sums}

In this section, we find the maximum total number of contacts of~$m$ vertices. Bowen~\cite{Bowen1966} answered this question for degrees, where~$m$ is at most~$q$. We answer it for contacts and for all~$m\ge3$, and we will also need the answer to bound the number of vertices with many contacts.

To bound the sum in Theorem~\ref{thm:sums}, we first compare the total number of contacts of all vertices with the sum of their degrees. We use the following standard facts~\cite{Diestel2017}. Every planar graph on~$n\ge3$ vertices is a spanning subgraph of a simple plane triangulation. Such a triangulation has~$3n-6$ edges and~$2n-4$ faces, where the outer face is also a triangle. A bipartite planar graph on~$n\ge3$ vertices has at most~$2n-4$ edges.

\begin{lemma}\label{lem:total}
Let~$G$ be a planar graph on~$n\ge4$ vertices with a connected partition into~$q$ parts. Then the vertices of~$G$ have at most~$2n+4q-12$ contacts in total.
\end{lemma}
\begin{proof}
New edges do not remove contacts, so we first add edges until~$G$ is a simple plane triangulation. The degrees then add up to~$2(3n-6)=6n-12$. A vertex can have fewer contacts than neighbors, because neighbors in its own part give no contact, and several neighbors in the same other part give only one. To bound this difference, we choose a spanning tree in each part. Together, these trees form a forest~$F$ with~$n-q$ edges.

For each vertex~$v$, the~$\deg_G(v)+1$ vertices of~$N[v]$ lie in exactly~$k_v+1$ parts, because we also count the part of~$v$. The edges of~$F$ between these vertices form a forest on~$N[v]$. Each of its connected components lies in one part, so it has at least~$k_v+1$ components. In a forest, the number of components is the number of vertices minus the number of edges, hence
\begin{equation*}
 k_v+1\le\deg_G(v)+1-|E(F[N[v]])|\,.
\end{equation*}

By this inequality, a vertex~$v$ has at most~$\deg_G(v)$ contacts, minus one for each edge of~$F$ with both ends in~$N[v]$. We add these inequalities for all vertices~$v$ and obtain
\begin{equation*}
 \sum_{v\in V(G)}k_v\le\sum_{v\in V(G)}\deg_G(v)-\sum_{v\in V(G)}|E(F[N[v]])|=6n-12-\sum_{v\in V(G)}|E(F[N[v]])|\,.
\end{equation*}
It remains to show that the last sum is at least~$4(n-q)$, because then the vertices of~$G$ have at most~$6n-12-4(n-q)=2n+4q-12$ contacts in total. In this sum, we count the same edge of~$F$ several times, once for each vertex~$v$ such that both ends of the edge lie in~$N[v]$. Since~$F$ has~$n-q$ edges, it is enough to find at least four such vertices~$v$ for each edge of~$F$.
\begin{figure}[!ht]
\centering
\begin{tikzpicture}[x=16mm,y=13.5mm]
 \coordinate (u3) at (-1,1); \coordinate (u1) at (0,1); \coordinate (u4) at (1,1);
 \coordinate (u5) at (-1.5,0); \coordinate (x) at (-0.5,0); \coordinate (z) at (0.5,0); \coordinate (u6) at (1.5,0);
 \coordinate (u7) at (-1,-1); \coordinate (u2) at (0,-1); \coordinate (u8) at (1,-1);
 \fill[black!14] (x)--(u1)--(z)--(u2)--cycle;
 \draw[ed] (u3)--(u5) (u3)--(x) (u1)--(x) (u1)--(z) (u4)--(z) (u4)--(u6) (u5)--(u7) (u6)--(z) (u7)--(x) (u2)--(x) (u2)--(z) (u2)--(u8) (u8)--(z);
 \draw[tree] (u5)--(x) (x)--(z) (u3)--(u1) (u1)--(u4) (u7)--(u2) (u6)--(u8);
 \foreach \pt/\name/\col in {u5/u_5/partA,x/x/partA,z/z/partA,u3/u_3/partB,u1/u_1/partB,u4/u_4/partB,u7/u_7/partC,u2/u_2/partC,u6/u_6/partD,u8/u_8/partD}
  \node[num,minimum size=5.6mm,fill=\col] at (\pt) {$\name$};
\end{tikzpicture}
\caption{The two triangles at an edge~$xz$ of~$F$.}\label{fig:edge}
\end{figure}
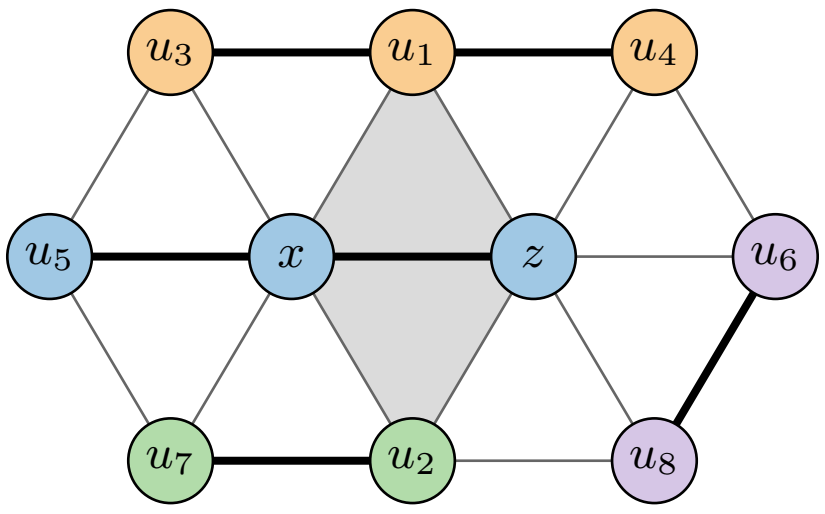

Let~$xz$ be an edge of~$F$. It lies on two faces of~$G$, and both of them are triangles. Let~$u_1$ and~$u_2$ be their third vertices. They are different, because otherwise, both faces would have the same boundary and~$G$ would be only this triangle, but~$n\ge4$. Both~$x$ and~$z$ lie in~$N[x]$ and~$N[z]$, because they are adjacent, and in~$N[u_1]$ and~$N[u_2]$, because~$u_1$ and~$u_2$ are adjacent to both of them. The four vertices are therefore~$x$, $z$, $u_1$, and~$u_2$, see Figure~\ref{fig:edge}. In this way, we have found four such vertices for each of the~$n-q$ edges of~$F$. This means that the sum of all numbers~$|E(F[N[v]])|$ is at least~$4(n-q)$, so the vertices of~$G$ have at most~$2n+4q-12$ contacts in total.
\end{proof}

Lemma~\ref{lem:total} bounds the number of contacts of all vertices of a graph, but in Theorem~\ref{thm:sums}, we choose any~$m$ vertices and count only their contacts. The following lemma lets us pass from all vertices to the chosen ones. It simplifies the graph such that the chosen vertices do not lose any contacts and each of the other vertices has at least two contacts, which we can later subtract from the bound for all vertices.

\begin{lemma}\label{lem:contract}
Let~$G$ be a planar graph with a connected partition into~$q\ge3$ parts, and let~$X\subseteq V(G)$. There is a simple plane triangulation~$H$ with~$X\subseteq V(H)$ and a connected partition of~$H$ into~$q$ parts with the following two properties.
\begin{enumerate}[label=\alph*),leftmargin=2em,itemsep=2pt,topsep=3pt]
\item Every vertex of~$X$ has at least as many contacts in~$H$ as in~$G$.
\item Every vertex of~$H$ outside~$X$ is a part on its own and has at least two contacts.
\end{enumerate}
\end{lemma}
\begin{proof}
We only need the contacts of the vertices of~$X$, so the other vertices do not have to stay in the graph. We start with~$H=G$ and repeat the following step. First, we add edges until~$H$ is a simple plane triangulation. This is possible, because~$H$ has at least~$q\ge3$ vertices, and no vertex loses contacts when we add edges. Then, if b)~does not hold for some vertex~$y\in V(H)\setminus X$, we remove~$y$ from~$H$ in such a way that there are still~$q$ connected parts and no other vertex has fewer contacts than before. Since~$H$ gets smaller each time, at some point b)~holds for all vertices in~$V(H)\setminus X$, and we stop. The vertices of~$X$ never have fewer contacts than in~$G$, so a)~holds as well.

It remains to show how we remove a vertex~$y\in V(H)\setminus X$ for which b)~does not hold. Either the part of~$y$ has other vertices, or~$y$ is a part on its own and has at most one contact.

Case~1: The part of~$y$ has other vertices. Since this part is connected, $y$~has a neighbor~$u$ in it. We contract the edge~$yu$ into~$u$, see Figure~\ref{fig:contract}. This means that we delete~$y$ and join~$u$ to all other neighbors of~$y$. The graph is still planar, and the part is still connected. All other neighbors of~$y$ are now adjacent to~$u$, and~$u$ lies in the same part as~$y$ did, so no vertex has fewer contacts than before.
\begin{figure}[!ht]
\centering
\begin{tikzpicture}[x=9mm,y=9mm]
 \begin{scope}
  \coordinate (y) at (0,0); \coordinate (u) at (1.5,0); \coordinate (v1) at (72:1.5); \coordinate (v2) at (144:1.5);
  \coordinate (v3) at (216:1.5); \coordinate (v4) at (288:1.5);
  \coordinate (v5) at (2.9,0);
  \draw[ed] (u)--(v1)--(v2)--(v3)--(v4)--(u);
  \draw[ed] (y)--(v1) (y)--(v2) (y)--(v3) (y)--(v4) (u)--(v5) (v1)--(v5)--(v4);
  \draw[wave] (y)--(u);
  \draw[tree] (u)--(v5) (v2)--(v3);
  \foreach \pt/\name/\col in {y/y/partA,u/u/partA,v5/v_5/partA,v1/v_1/partB,v2/v_2/partC,v3/v_3/partC,v4/v_4/partD}
   \node[num,minimum size=5.4mm,fill=\col] at (\pt) {$\name$};
  \node[subcap,anchor=east] at (-1.75,0) {a)};
 \end{scope}
 \begin{scope}[xshift=68mm]
  \coordinate (y) at (0,0); \coordinate (u) at (1.5,0); \coordinate (v1) at (72:1.5); \coordinate (v2) at (144:1.5);
  \coordinate (v3) at (216:1.5); \coordinate (v4) at (288:1.5);
  \coordinate (v5) at (2.9,0);
  \draw[ed] (u)--(v1)--(v2)--(v3)--(v4)--(u);
  \draw[ed] (u)--(v5) (v1)--(v5)--(v4);
  \draw[newedge] (u)--(v2) (u)--(v3);
  \draw[tree] (u)--(v5) (v2)--(v3);
  \foreach \pt/\name/\col in {u/u/partA,v5/v_5/partA,v1/v_1/partB,v2/v_2/partC,v3/v_3/partC,v4/v_4/partD}
   \node[num,minimum size=5.4mm,fill=\col] at (\pt) {$\name$};
  \node[subcap,anchor=east] at (-1.75,0) {b)};
 \end{scope}
\end{tikzpicture}
\caption{Case~1 before and after we contract the edge~$yu$.}\label{fig:contract}
\end{figure}
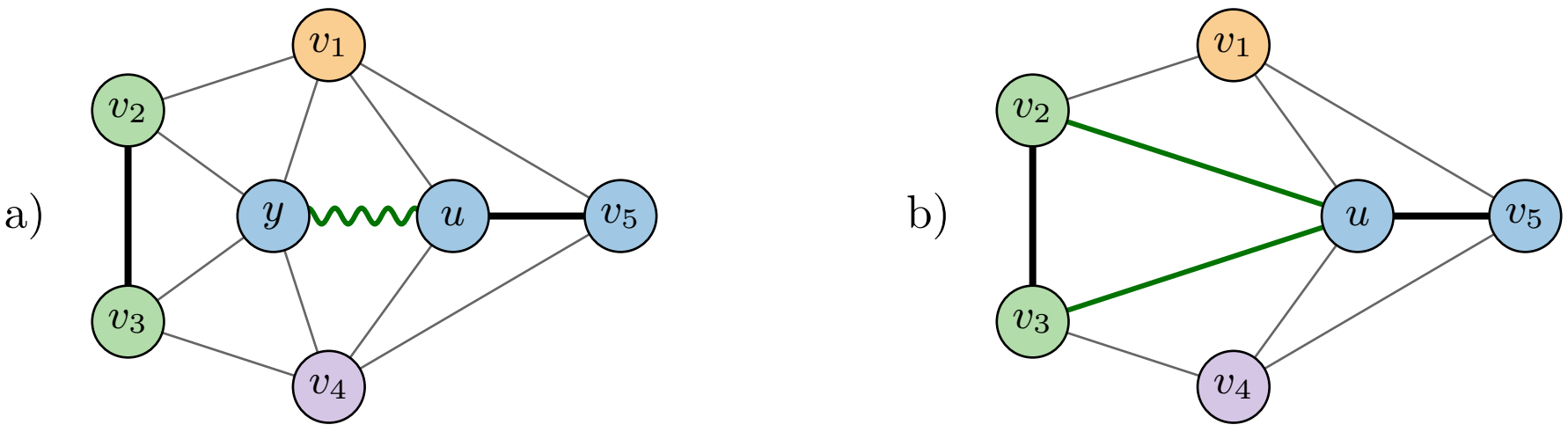

Case~2: The vertex~$y$ is a part on its own and has at most one contact. All neighbors of~$y$ then lie in the same part~$P$, because otherwise~$y$ would have more than one contact. We choose any neighbor~$u$ of~$y$ and again contract the edge~$yu$ into~$u$, see Figure~\ref{fig:divide}. The part~$\{y\}$ disappears, so we divide~$P$ into two connected parts. We put~$u$ into the first part and all other neighbors of~$y$ into the second part. Since~$H$ was a triangulation, $y$~had at least two neighbors, so the second part is not empty. The edges from~$y$ to two consecutive neighbors in the cyclic order around~$y$ lay on the boundary of the same face. This face was a triangle, so the two neighbors were adjacent, see Figure~\ref{fig:divide}a). Without~$u$, the other neighbors of~$y$ are therefore still connected by a path in this order, so the second part is connected. We add the remaining vertices of~$P$ one after another. Since~$H[P]$ is connected, one of them always has a neighbor in one of the two parts, and we add it to this part.
\begin{figure}[!ht]
\centering
\begin{tikzpicture}[x=9mm,y=9mm]
 \begin{scope}
  \coordinate (y) at (0,0); \coordinate (u) at (1.5,0); \coordinate (v1) at (72:1.5); \coordinate (v2) at (144:1.5);
  \coordinate (v3) at (216:1.5); \coordinate (v4) at (288:1.5);
  \coordinate (v5) at (2.8,.75); \coordinate (v6) at (2.8,-.75); \coordinate (v7) at (-2.5,0);
  \draw[ed] (u)--(v1)--(v2)--(v3)--(v4)--(u);
  \draw[ed] (v5)--(u)--(v6)--(v5)--(v1) (v6)--(v4) (v2)--(v7)--(v3);
  \draw[ed] (y)--(v1) (y)--(v2) (y)--(v3) (y)--(v4);
  \draw[wave] (y)--(u);
  \draw[tree] (v5)--(u)--(v6) (u)--(v1)--(v2)--(v3)--(v4) (v2)--(v7);
  \foreach \pt/\name/\col in {y/y/partA,u/u/partB,v1/v_1/partB,v2/v_2/partB,v3/v_3/partB,v4/v_4/partB,v5/v_5/partB,v6/v_6/partB,v7/v_7/partB}
   \node[num,minimum size=5.4mm,fill=\col] at (\pt) {$\name$};
  \node[subcap,anchor=east] at (-3,0) {a)};
 \end{scope}
 \begin{scope}[xshift=68mm]
  \coordinate (y) at (0,0); \coordinate (u) at (1.5,0); \coordinate (v1) at (72:1.5); \coordinate (v2) at (144:1.5);
  \coordinate (v3) at (216:1.5); \coordinate (v4) at (288:1.5);
  \coordinate (v5) at (2.8,.75); \coordinate (v6) at (2.8,-.75); \coordinate (v7) at (-2.5,0);
  \draw[ed] (u)--(v1)--(v2)--(v3)--(v4)--(u);
  \draw[ed] (v5)--(u)--(v6)--(v5)--(v1) (v6)--(v4) (v2)--(v7)--(v3);
  \draw[newedge] (u)--(v2) (u)--(v3);
  \draw[tree] (v5)--(u)--(v6) (v1)--(v2)--(v3)--(v4) (v2)--(v7);
  \foreach \pt/\name/\col in {u/u/partA,v5/v_5/partA,v6/v_6/partA,v1/v_1/partB,v2/v_2/partB,v3/v_3/partB,v4/v_4/partB,v7/v_7/partB}
   \node[num,minimum size=5.4mm,fill=\col] at (\pt) {$\name$};
  \node[subcap,anchor=east] at (-3,0) {b)};
 \end{scope}
\end{tikzpicture}
\caption{Case~2 before and after we contract the edge~$yu$.}\label{fig:divide}
\end{figure}
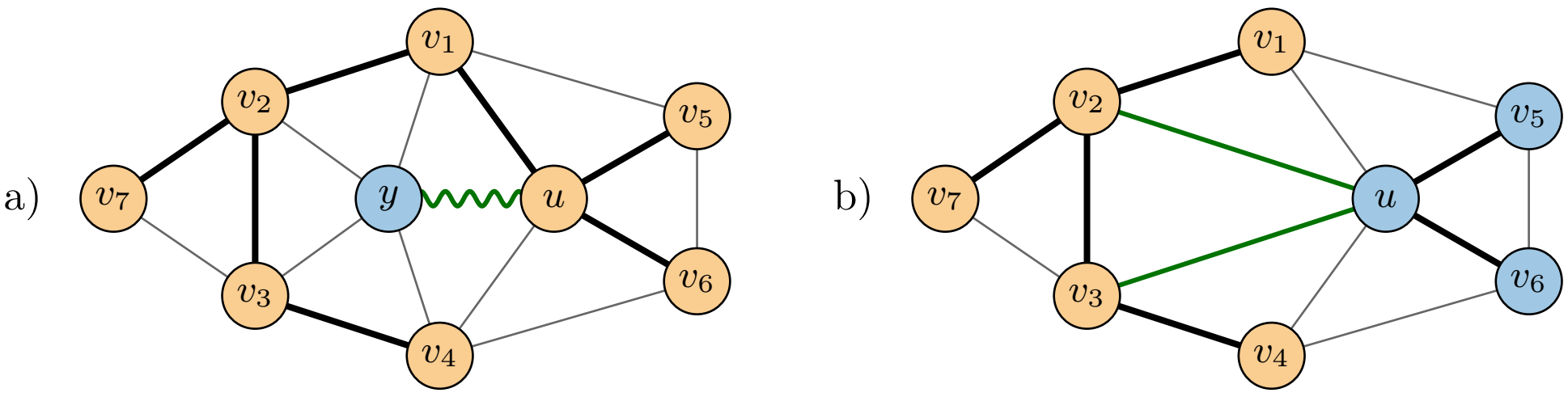

After this step, no vertex has fewer contacts than before. Indeed, only the neighbors of~$y$ had a contact with~$\{y\}$. Since~$u$ is now adjacent to all other neighbors of~$y$, it has a contact with the second part instead, and the other neighbors of~$y$ have a contact with the first part instead. A vertex outside~$P$ that had a contact with~$P$ now has a contact with at least one of the two parts. All other contacts have not changed.
\end{proof}

To prove Theorem~\ref{thm:sums}, we have to bound~$k_G(X)$ for every set~$X$ of~$m$ vertices of a planar graph~$G$. By Lemma~\ref{lem:contract}, there is a triangulation~$H$ in which each vertex of~$X$ has at least as many contacts as in~$G$ and each vertex outside~$X$ is a part on its own. Therefore, $k_G(X)\le k_H(X)$, and it is enough to bound~$k_H(X)$.

We first compare the number~$k_H(X)$ of contacts of the vertices of~$X$ in~$H$ with their degrees, because we know the sum of all degrees in the triangulation~$H$. A vertex has no contact with its own part, so we can subtract the neighbors inside the parts.

\begin{fact}\label{fact:degrees}
Let~$H$ be a graph with a connected partition into~$q$ parts, and let~$X\subseteq V(H)$. If each vertex of~$H$ outside~$X$ is a part on its own, then
\begin{equation*}
 k_H(X)\le\sum_{x\in X}\deg_H(x)-2(|V(H)|-q)\,.
\end{equation*}
If equality holds, then for each vertex~$x\in X$, all neighbors of~$x$ outside its part lie in different parts.
\end{fact}
\begin{proof}
The~$q$ parts of~$H$ are connected and have~$|V(H)|$ vertices in total, so there are at least~$|V(H)|-q$ edges inside them. These edges lie in~$H[X]$, because each vertex outside~$X$ is a part on its own. In the sum of the degrees, each of these edges is counted twice, once at each end. Therefore, the vertices of~$X$ have in total at most~$\sum_{x\in X}\deg_H(x)-2(|V(H)|-q)$ neighbors outside their parts. Each contact of a vertex comes from at least one of these neighbors, so~$k_H(X)$ is at most this number. If two of these neighbors of a vertex~$x$ lie in the same part, then they give~$x$ only one contact, so equality does not hold.
\end{proof}

We now show that~$k_H(X)\le3m+3q-12$, which is one of the three bounds in Theorem~\ref{thm:sums}. In the following lemma, we subtract the edges between vertices outside~$X$ and also describe the case of equality. We will need this for~$r=11$ and for~$r=6$ in Theorem~\ref{thm:counts}.

\begin{lemma}\label{lem:edges}
Let~$H$ be a simple plane triangulation with a connected partition into~$q$ parts, let~$X$ be a set of~$m\ge4$ vertices of~$H$, and let~$Y=V(H)\setminus X$. If each vertex of~$Y$ is a part on its own, then
\begin{equation*}
 k_H(X)\le3m+3q-12-|E(H[Y])|\,.
\end{equation*}
If~$k_H(X)=3m+3q-12$, then~$H[Y]$ has no edges, there are exactly~$2m+4(q-|Y|)-12$ contacts in the partition of~$H[X]$, and equality holds in Fact~\ref{fact:degrees}.
\end{lemma}
\begin{proof}
We will bound~$k_H(X)-|E(X,Y)|$ and~$k_H(X)+|E(X,Y)|$ separately and then add the two bounds. Each vertex of~$Y$ is a part on its own, so each edge between~$X$ and~$Y$ gives one contact to a vertex of~$X$. The remaining~$q-|Y|$ parts form a connected partition of~$H[X]$, and the other~$k_H(X)-|E(X,Y)|$ contacts are contacts in this partition. Since~$m\ge4$, we obtain from Lemma~\ref{lem:total} that
\begin{equation*}
 k_H(X)-|E(X,Y)|\le2m+4(q-|Y|)-12\,.
\end{equation*}

If we add~$|E(X,Y)|$ to the sum of the degrees of the vertices of~$X$, then we count each edge of~$H$ twice, except for the edges of~$H[Y]$. The triangulation~$H$ has~$3|V(H)|-6$ edges, so we obtain from Fact~\ref{fact:degrees} that
\begin{align*}
 k_H(X)+|E(X,Y)|&\le2(3|V(H)|-6)-2|E(H[Y])|-2(|V(H)|-q)\\
 &=4|V(H)|+2q-12-2|E(H[Y])|\,.
\end{align*}

We add the two bounds. Since~$|V(H)|=m+|Y|$, this gives~$2k_H(X)\le6m+6q-24-2|E(H[Y])|$, and we obtain the inequality in the lemma.

Now let~$k_H(X)=3m+3q-12$. By this inequality, $H[Y]$~has no edges, and equality holds in both bounds that we have added. In the first bound, this means that there are exactly~$2m+4(q-|Y|)-12$ contacts in the partition of~$H[X]$. The second bound comes from Fact~\ref{fact:degrees}, so equality holds there as well.
\end{proof}

We are now ready to prove Theorem~\ref{thm:sums}.

\begin{again}{\ref{thm:sums}}
Let~$m,q\ge3$ be integers. The maximum total number of contacts of~$m$ vertices in a planar graph with a connected partition into~$q$ parts is
\begin{equation*}
 \min\{2m+4q-12,\;3m+3q-12,\;6m+2q-16\}\,.
\end{equation*}
\end{again}
\begin{proof}
We first show that the total number of contacts of~$m$ vertices is at most each of the three expressions in the theorem. Then we give examples with equality.

Let~$G$ be a planar graph with a connected partition into~$q$ parts, and let~$X$ be a set of~$m$ vertices of~$G$. Let~$H$ be the triangulation from Lemma~\ref{lem:contract}, and let~$Y=V(H)\setminus X$. By this lemma, each vertex of~$Y$ is a part on its own and~$k_G(X)\le k_H(X)$, so it is enough to show that~$k_H(X)$ is at most each of the three expressions.

We begin with the bounds~$2m+4q-12$ and~$3m+3q-12$. If~$m=3$, then~$k_H(X)\le3(q-1)$, because every vertex has at most~$q-1$ contacts. In this case, $3m+3q-12=3(q-1)$, and~$2m+4q-12=4q-6$ is not smaller, because~$q\ge3$. Now let~$m\ge4$. The graph~$H$ has~$m+|Y|$ vertices, so by Lemma~\ref{lem:total}, they have at most~$2(m+|Y|)+4q-12$ contacts in total. At least~$2|Y|$ of these contacts belong to the vertices of~$Y$, because each of them has at least two contacts by Lemma~\ref{lem:contract}. Therefore, $k_H(X)\le2m+4q-12$. By Lemma~\ref{lem:edges}, we also have~$k_H(X)\le3m+3q-12$.

For the bound~$6m+2q-16$, we use Fact~\ref{fact:degrees} for all~$m\ge3$. The planar graph~$H[X]$ has at most~$3m-6$ edges. The edges between~$X$ and~$Y$ form a bipartite planar graph on the~$|V(H)|$ vertices of~$H$, so there are at most~$2|V(H)|-4$ of them. In the sum of the degrees of the vertices of~$X$, the edges of~$H[X]$ are counted twice and the edges between~$X$ and~$Y$ once. Together, we obtain
\begin{equation*}
 k_H(X)\le2(3m-6)+2|V(H)|-4-2(|V(H)|-q)=6m+2q-16\,.
\end{equation*}

We have now proved all three bounds, so the total number of contacts of~$m$ vertices is at most the minimum in the theorem. It remains to show that this minimum is attained for all~$m,q\ge3$. If~$m\le q$, then~$3m+3q-12\le2m+4q-12$, so the minimum is~$\min\{3m+3q-12,\,6m+2q-16\}$. This is the known maximum sum of~$m$ degrees in a planar graph on~$q$ vertices~\cite{Bowen1966,WestWill1993}. We take a graph with this maximum and let each of its vertices be a part, so the numbers of contacts are the degrees.

Now let~$m>q$. We give an example with~$2m+4q-12$ contacts. Since we have already proved all three upper bounds, this is then also the minimum in the theorem. We start with a simple plane triangulation on~$q$ vertices, each of which is a part. These vertices have~$2(3q-6)=6q-12$ contacts in total. We take a face with the vertices~$u$, $v$, and~$z$. Inside this face, we draw a path that starts at~$u$ and has~$m-q$ new vertices, and we join each new vertex to~$v$ on one side of the path and to~$z$ on the other side. We add all new vertices to the part of~$u$. The vertices~$v$ and~$z$ already had a contact with this part, so the old vertices keep their numbers of contacts. Each new vertex has exactly two contacts, one with the part of~$v$ and one with the part of~$z$. Together, the~$m$ vertices have~$6q-12+2(m-q)=2m+4q-12$ contacts.
\end{proof}

From this theorem, we also obtain the maximum sum of all numbers~$k_x$ that are at least~$r$, where~$r\ge12$.

\begin{corollary}\label{cor:large}
Let~$q>r\ge12$ be integers. The maximum sum of all numbers~$k_x\ge r$ in a planar graph with a connected partition into~$q$ parts is equal to the maximum sum of all degrees at least~$r$ in a planar graph on~$q$ vertices.
\end{corollary}
\begin{proof}
If the parts are single vertices, then contacts are degrees, so it is enough to prove an upper bound. Let~$m$ be the number of vertices with at least~$r$ contacts. If~$m\le2$, then these vertices have at most~$2(q-1)$ contacts in total, because every vertex has at most~$q-1$ contacts. If~$m\ge3$, then they have at least~$rm$ and, by Theorem~\ref{thm:sums}, at most~$6m+2q-16$ contacts in total. This gives~$m\le(2q-16)/(r-6)$, so the total number is at most~$2q-16+6\lfloor(2q-16)/(r-6)\rfloor$. West and Will~\cite{WestWill1993} showed that for all~$q>r$, the larger of these two bounds is the maximum for degrees.
\end{proof}

\section{Vertices with many contacts}\label{sec:many}

In this section, we find out how many vertices can have many contacts. Erd\H{o}s and Griggs asked this question for degrees, and in our algorithm for dominating sets~\cite{Wawrzyniak2026v1}, we needed an upper bound for the number of vertices with at least six contacts. Theorem~\ref{thm:counts} gives the maximum number of vertices with at least~$r$ contacts for every fixed~$r\ge3$ and all large~$q$.

The upper bounds come from Theorem~\ref{thm:sums}, because~$m$ vertices with at least~$r$ contacts each have at least~$rm$ contacts in total. To prove Theorem~\ref{thm:counts}, we need two more things. For~$r\le5$, we need examples that reach the upper bound, and we obtain them by replacing the vertices of a triangulation by paths. For~$r\ge6$, the known examples for degrees already reach the maximum, but Theorem~\ref{thm:sums} alone is not enough for the upper bound if~$r=11$ or if~$r=6$ and~$q$ is odd. We first prove what we need for~$r\le5$ and~$r=6$, and then the theorem itself.

We begin with~$r\le5$. The following lemma says how many vertices with at least~$r$ contacts we obtain when we replace the vertices of a triangulation by paths.

\begin{lemma}\label{lem:split}
Let~$r\ge3$ be an integer, and let~$T$ be a simple plane triangulation on~$q\ge4$ vertices. There is a planar graph with a connected partition into~$q$ parts such that each part induces a path and at least
\begin{equation*}
 \sum_{v\in V(T)}\left\lfloor\frac{\deg_T(v)-2}{r-2}\right\rfloor
\end{equation*}
vertices have at least~$r$ contacts.
\end{lemma}
\begin{proof}
In this proof, we first show how to replace a vertex~$v$ of~$T$ with enough contacts by a path in which every vertex has at least~$r$ contacts. Then we show that all vertices outside this path keep their contacts. We can therefore replace the vertices of~$T$ one after another, and at the end, we add up the numbers of vertices that we have obtained.

At the beginning, every vertex of~$T$ is a part on its own. We go through the vertices of~$T$ one after another. Let~$v$ be the next vertex, and let~$d=\deg_T(v)$. Since~$T$ is simple, $v$~had~$d$ contacts before the first replacement, and it has kept them since then. In the part of~$v$, we want to obtain at least~$n=\lfloor(d-2)/(r-2)\rfloor$ vertices with at least~$r$ contacts. If~$n=0$, then we do not have to do anything. If~$n=1$, then~$d\ge r$, so it is enough to keep~$v$.

Let~$n\ge2$. We will replace~$v$ by a path on~$n$ vertices such that one contact is shared by the whole path and every two consecutive vertices of the path share one more. The vertex~$v$ can have several neighbors in the same part, because this part can already be a path. In each of the~$d$ parts with which~$v$ has a contact, we therefore mark one neighbor of~$v$. One of the marked vertices will be adjacent to the whole path, and we denote it by~$u$. We list all other neighbors of~$v$ in their order around~$v$, beginning just after~$u$ and ending just before~$u$. There are~$d-1$ marked vertices on this list, so there are~$d-2$ gaps between consecutive marked vertices. In Figure~\ref{fig:split}a), we have~$d=8$, and the marked vertices have a thick outline. Those on the list are~$x_1,\dots,x_7$, and the numbers show the six gaps. The vertices~$x_4'$ and~$x_7'$ are not marked, because they lie in the same parts as~$x_4$ and~$x_7$.
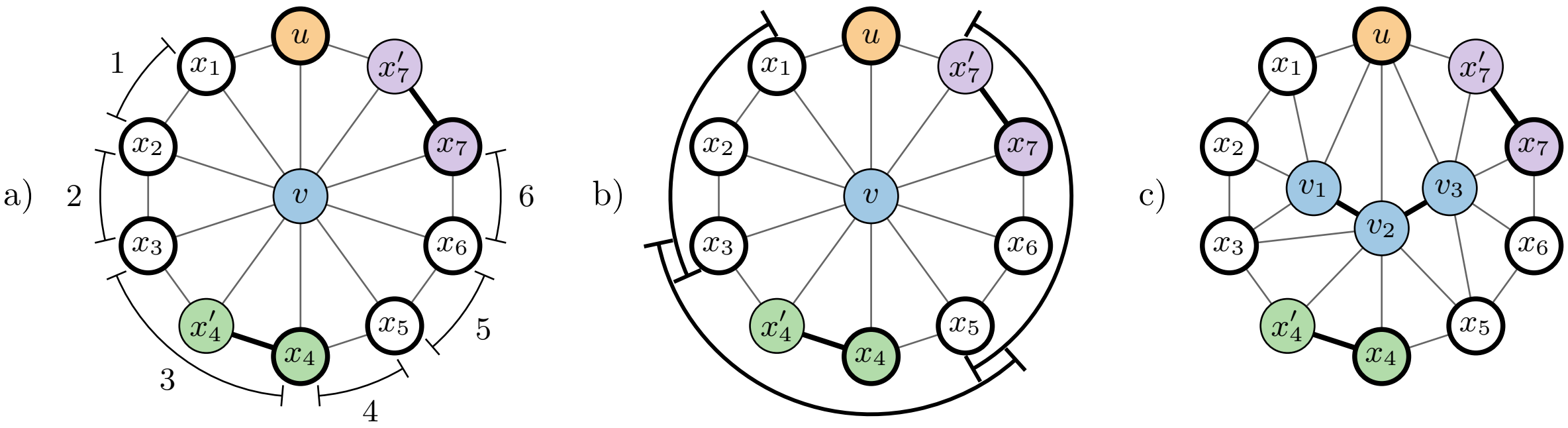
\begin{figure}[!ht]
\centering
\begin{tikzpicture}[x=8mm,y=8mm]
 \begin{scope}
  \coordinate (u) at (90:2);
  \coordinate (x1) at (126:2);
  \coordinate (x2) at (162:2);
  \coordinate (x3) at (198:2);
  \coordinate (o1) at (234:2);
  \coordinate (x4) at (270:2);
  \coordinate (x5) at (306:2);
  \coordinate (x6) at (342:2);
  \coordinate (x7) at (18:2);
  \coordinate (o2) at (54:2);
  \coordinate (v) at (0,0);
  \draw[ed] (u)--(x1)--(x2)--(x3)--(o1)--(x4)--(x5)--(x6)--(x7)--(o2)--(u);
  \draw[ed] (v)--(u) (v)--(x1) (v)--(x2) (v)--(x3) (v)--(o1) (v)--(x4) (v)--(x5) (v)--(x6) (v)--(x7) (v)--(o2);
  \draw[tree] (o1)--(x4) (x7)--(o2);
  \foreach \pt/\name/\col in {u/u/partB,x1/x_1/white,x2/x_2/white,x3/x_3/white,o1/x_4'/partC,x4/x_4/partC,x5/x_5/white,x6/x_6/white,x7/x_7/partD,o2/x_7'/partD,v/v/partA}
   \node[num,minimum size=5.4mm,fill=\col] at (\pt) {$\name$};
  \foreach \pt in {u,x1,x2,x3,x4,x5,x6,x7} \node[num,minimum size=5.4mm,fill=none,line width=1.4pt] at (\pt) {};
  \draw[|-|,line width=.5pt] (131:2.5) arc (131:157:2.5) node[midway,shift={(144:2.6mm)},font=\footnotesize] {1};
  \draw[|-|,line width=.5pt] (167:2.5) arc (167:193:2.5) node[midway,shift={(180:2.6mm)},font=\footnotesize] {2};
  \draw[|-|,line width=.5pt] (203:2.5) arc (203:265:2.5) node[midway,shift={(234:2.6mm)},font=\footnotesize] {3};
  \draw[|-|,line width=.5pt] (275:2.5) arc (275:301:2.5) node[midway,shift={(288:2.6mm)},font=\footnotesize] {4};
  \draw[|-|,line width=.5pt] (311:2.5) arc (311:337:2.5) node[midway,shift={(324:2.6mm)},font=\footnotesize] {5};
  \draw[|-|,line width=.5pt] (347:2.5) arc (347:373:2.5) node[midway,shift={(360:2.6mm)},font=\footnotesize] {6};
  \node[subcap,anchor=east] at (-3.15,0) {a)};
 \end{scope}
 \begin{scope}[xshift=57mm]
  \coordinate (u) at (90:2);
  \coordinate (x1) at (126:2);
  \coordinate (x2) at (162:2);
  \coordinate (x3) at (198:2);
  \coordinate (o1) at (234:2);
  \coordinate (x4) at (270:2);
  \coordinate (x5) at (306:2);
  \coordinate (x6) at (342:2);
  \coordinate (x7) at (18:2);
  \coordinate (o2) at (54:2);
  \coordinate (v) at (0,0);
  \draw[ed] (u)--(x1)--(x2)--(x3)--(o1)--(x4)--(x5)--(x6)--(x7)--(o2)--(u);
  \draw[ed] (v)--(u) (v)--(x1) (v)--(x2) (v)--(x3) (v)--(o1) (v)--(x4) (v)--(x5) (v)--(x6) (v)--(x7) (v)--(o2);
  \draw[tree] (o1)--(x4) (x7)--(o2);
  \foreach \pt/\name/\col in {u/u/partB,x1/x_1/white,x2/x_2/white,x3/x_3/white,o1/x_4'/partC,x4/x_4/partC,x5/x_5/white,x6/x_6/white,x7/x_7/partD,o2/x_7'/partD,v/v/partA}
   \node[num,minimum size=5.4mm,fill=\col] at (\pt) {$\name$};
  \foreach \pt in {u,x1,x2,x3,x4,x5,x6,x7} \node[num,minimum size=5.4mm,fill=none,line width=1.4pt] at (\pt) {};
  \draw[|-|,line width=1.1pt] (120:2.5) arc (120:204:2.5);
  \draw[|-|,line width=1.1pt] (192:2.72) arc (192:312:2.72);
  \draw[|-|,line width=1.1pt] (300:2.5) arc (300:420:2.5);
  \node[subcap,anchor=east] at (-2.9,0) {b)};
 \end{scope}
 \begin{scope}[xshift=108mm]
  \coordinate (u) at (90:2);
  \coordinate (x1) at (126:2);
  \coordinate (x2) at (162:2);
  \coordinate (x3) at (198:2);
  \coordinate (o1) at (234:2);
  \coordinate (x4) at (270:2);
  \coordinate (x5) at (306:2);
  \coordinate (x6) at (342:2);
  \coordinate (x7) at (18:2);
  \coordinate (o2) at (54:2);
  \coordinate (v1) at (-.85,.1); \coordinate (v2) at (0,-.4); \coordinate (v3) at (.85,.1);
  \draw[ed] (u)--(x1)--(x2)--(x3)--(o1)--(x4)--(x5)--(x6)--(x7)--(o2)--(u);
  \draw[ed] (v1)--(u) (v1)--(x1) (v1)--(x2) (v1)--(x3) (v2)--(u) (v2)--(x3) (v2)--(o1) (v2)--(x4) (v2)--(x5) (v3)--(u) (v3)--(x5) (v3)--(x6) (v3)--(x7) (v3)--(o2);
  \draw[tree] (o1)--(x4) (x7)--(o2) (v1)--(v2)--(v3);
  \foreach \pt/\name/\col in {u/u/partB,x1/x_1/white,x2/x_2/white,x3/x_3/white,o1/x_4'/partC,x4/x_4/partC,x5/x_5/white,x6/x_6/white,x7/x_7/partD,o2/x_7'/partD,v1/v_1/partA,v2/v_2/partA,v3/v_3/partA}
   \node[num,minimum size=5.4mm,fill=\col] at (\pt) {$\name$};
  \foreach \pt in {u,x1,x2,x3,x4,x5,x6,x7} \node[num,minimum size=5.4mm,fill=none,line width=1.4pt] at (\pt) {};
  \node[subcap,anchor=east] at (-2.5,0) {c)};
 \end{scope}
\end{tikzpicture}
\caption{Replacing a vertex~$v$ by a path for~$r=4$.}\label{fig:split}
\end{figure}

We divide these gaps from left to right into~$n$ groups. Each group gets~$r-2$ gaps, which is possible because~$n(r-2)\le d-2$, and the last group also gets all remaining gaps. We then cut the list into~$n$ segments, one for each group, such that the marked vertex between two consecutive groups belongs to both segments. For~$r=4$, the example has~$n=3$ groups of two gaps, and Figure~\ref{fig:split}b) shows the three segments. The first segment goes from~$x_1$ to~$x_3$, the second one from~$x_3$ to~$x_5$, and the third one from~$x_5$ to~$x_7'$, the last vertex of the list. The unmarked vertices stay in the segments as well, also those at the two ends of the list.

In a small disk around the old place of~$v$, we draw a path on~$n$ vertices, one for each segment in the order of the list, see Figure~\ref{fig:split}c). On one side of the path, we join all its vertices to~$u$. On the other side, we join each of them to all vertices of its segment. The segments have the same order as the vertices of the path, and two consecutive segments share only one vertex, so we can draw these edges without crossings.

Each segment belongs to a group of at least~$r-2$ gaps, so it contains at least~$r-1$ marked vertices. Together with~$u$, these are at least~$r$ vertices in different parts, so each vertex of the path has at least~$r$ contacts. The whole path is one part, and exactly the old neighbors of~$v$ are adjacent to it. This means that the vertices of all other parts keep their contacts. We have therefore obtained~$n$ vertices with at least~$r$ contacts in the part of~$v$. When we add these numbers for all vertices of~$T$, we obtain the sum in the lemma.
\end{proof}

We now have to choose the triangulation~$T$ such that the sum in Lemma~\ref{lem:split} is equal to the upper bound for~$r\le5$. The following lemma shows that this is possible.

\begin{lemma}\label{lem:triangulations}
Let~$r\in\{3,4,5\}$. For all sufficiently large~$q$, there is a simple plane triangulation~$T$ on~$q$ vertices such that
\begin{equation*}
 \sum_{v\in V(T)}\left\lfloor\frac{\deg_T(v)-2}{r-2}\right\rfloor=\left\lfloor\frac{4q-12}{r-2}\right\rfloor\,.
\end{equation*}
\end{lemma}
\begin{proof}
In this proof, we first find out which degrees the triangulation should have, and for~$r=3$, every triangulation is suitable. Then we construct a suitable triangulation, first for~$r=4$ and then for~$r=5$. For~$r=5$, we first use one wheel, which gives only multiples of six as numbers of vertices. We then show how to add small wheels to reach every other large~$q$.

Let~$T$ be a simple plane triangulation on~$q$ vertices. It has~$3q-6$ edges, so its degrees add up to~$6q-12$. In the sum in the lemma, we subtract two for each of the~$q$ vertices, so without rounding, this sum is equal to~$(4q-12)/(r-2)$. If all its fractions, except for at most one, are integers, then it makes no difference whether we round down each fraction or only the whole sum. It is therefore enough to find a triangulation in which~$\deg_T(v)-2$ is divisible by~$r-2$ for all vertices~$v$, except for at most one. For~$r=3$, every simple plane triangulation has this property.

For~$r=4$ and~$r=5$, we build the triangulation from wheels. A~\textbf{wheel} is a cycle, called its \textbf{rim}, together with one vertex inside that is adjacent to the whole rim. We draw one or more wheels and then add new vertices outside until every face is a triangle.

For~$r=4$, the number~$\deg_T(v)-2$ should be divisible by~$r-2=2$, so the degrees should be even. We therefore start with one wheel whose rim has even length~$n\ge4$. If we add one vertex outside and join it to the whole rim, then we obtain a simple plane triangulation on~$n+2$ vertices. The vertices of the rim have degree four, and the two other vertices have degree~$n$, see Figure~\ref{fig:wheels}a), where~$n=6$ and the numbers are the degrees. This covers all even~$q\ge6$. For odd~$q\ge9$, we need a second wheel, with a rim of length four. Before we add the vertex outside, we glue this wheel to the first one along one edge of their rims. The vertex outside is then adjacent to all~$n+2$ vertices of the two rims, and we obtain a simple plane triangulation on~$n+5$ vertices, see Figure~\ref{fig:wheels}b). The two ends of the common edge have degree six, and all other vertices of the rims still have degree four. The two vertices inside the wheels and the vertex outside have the degrees~$n$, $4$, and~$n+2$, so all degrees are even again. Therefore, $\deg_T(v)-2$~is divisible by~$r-2=2$ for every vertex~$v$, as required, and the lemma holds for~$r=4$ and all~$q\ge8$.
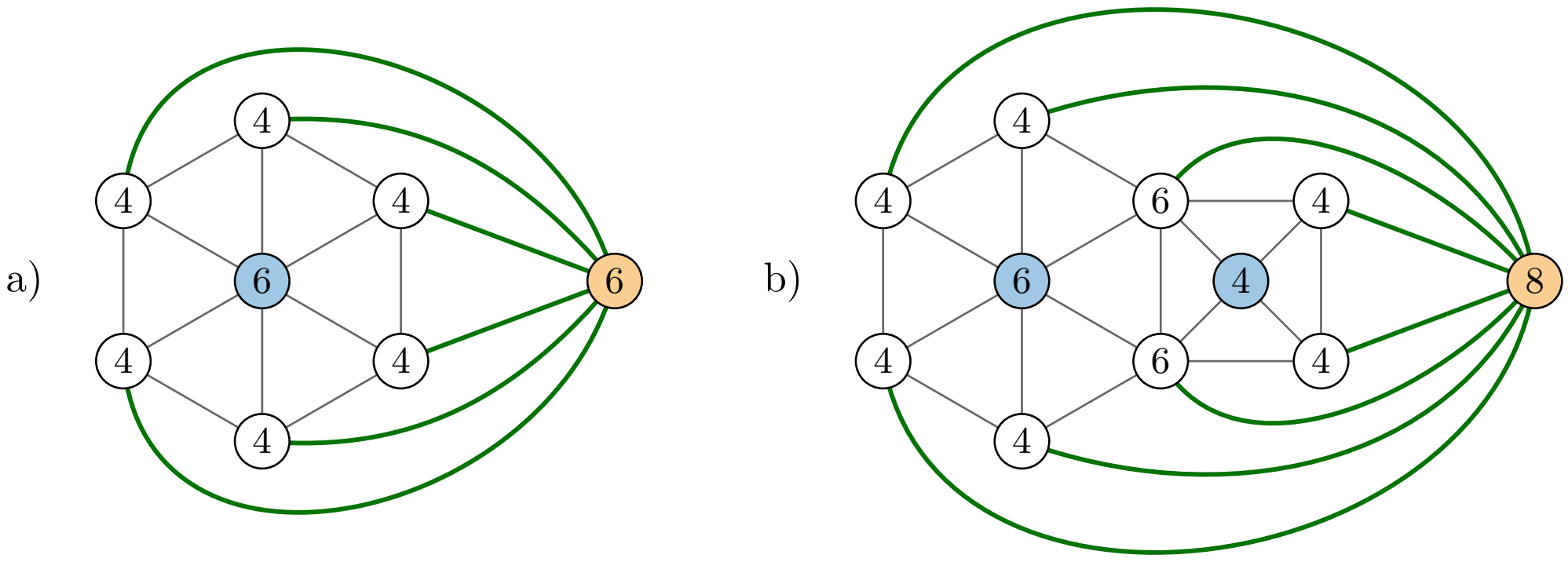
\begin{figure}[!ht]
\centering
\begin{tikzpicture}[x=9mm,y=9mm]
 \begin{scope}
  \coordinate (c) at (0,0); \foreach \i in {1,...,6} \coordinate (x\i) at (60*\i-30:1.5);
  \coordinate (z) at (3.3,0);
  \begin{pgfinterruptboundingbox}
  \draw[newedge] (x1)--(z)--(x6) (x2) to[out=5,in=130] (z) (x5) to[out=-5,in=-130] (z) (x3) to[out=85,in=105,looseness=1.3] (z) (x4) to[out=-85,in=-105,looseness=1.3] (z);
  \end{pgfinterruptboundingbox}
  \path (0,-2.25)--(0,2.25);
  \draw[ed] (x1)--(x2)--(x3)--(x4)--(x5)--(x6)--(x1); \foreach \i in {1,...,6} \draw[ed] (c)--(x\i);
  \node[num,fill=white] at (x1) {4}; \node[num,fill=white] at (x2) {4}; \node[num,fill=white] at (x3) {4}; \node[num,fill=white] at (x4) {4}; \node[num,fill=white] at (x5) {4}; \node[num,fill=white] at (x6) {4};
  \node[num,fill=partA] at (c) {6}; \node[num,fill=partB] at (z) {6};
  \node[subcap,anchor=east] at (-1.9,0) {a)};
 \end{scope}
 \begin{scope}[xshift=64mm]
  \coordinate (c) at (0,0); \foreach \i in {1,...,6} \coordinate (x\i) at (60*\i-30:1.5);
  \coordinate (y1) at (2.8,.75); \coordinate (y2) at (2.8,-.75); \coordinate (d) at (2.05,0); \coordinate (z) at (4.8,0);
  \begin{pgfinterruptboundingbox}
  \draw[newedge] (y1)--(z)--(y2) (x1) to[out=60,in=130] (z) (x6) to[out=-60,in=-130] (z) (x2) to[out=20,in=114] (z) (x5) to[out=-20,in=-114] (z) (x3) to[out=80,in=98,looseness=1.2] (z) (x4) to[out=-80,in=-98,looseness=1.2] (z);
  \end{pgfinterruptboundingbox}
  \path (0,-2.62)--(0,2.62);
  \draw[ed] (x1)--(x2)--(x3)--(x4)--(x5)--(x6)--(x1); \foreach \i in {1,...,6} \draw[ed] (c)--(x\i);
  \draw[ed] (x1)--(y1)--(y2)--(x6); \foreach \v in {x1,y1,y2,x6} \draw[ed] (d)--(\v);
  \node[num,fill=white] at (x1) {6}; \node[num,fill=white] at (x2) {4}; \node[num,fill=white] at (x3) {4}; \node[num,fill=white] at (x4) {4}; \node[num,fill=white] at (x5) {4}; \node[num,fill=white] at (x6) {6}; \node[num,fill=white] at (y1) {4}; \node[num,fill=white] at (y2) {4};
  \node[num,fill=partA] at (c) {6}; \node[num,fill=partA] at (d) {4}; \node[num,fill=partB] at (z) {8};
  \node[subcap,anchor=east] at (-1.9,0) {b)};
 \end{scope}
\end{tikzpicture}
\caption{Triangulations for~$r=4$ with~$q=8$ and~$q=11$.}\label{fig:wheels}
\end{figure}

For~$r=5$, the number~$\deg_T(v)-2$ should be divisible by~$r-2=3$, so the degrees should be two modulo three, for example five or eight. We start with one wheel whose rim has length~$n\ge5$, where~$n$ is two modulo three. The vertex inside has degree~$n$. The vertices of the rim have degree three, so each of them needs two more neighbors.

For each edge of the rim, we place one new vertex outside the wheel and join it to both ends of this edge. Each vertex of the rim now has degree five, because it lies on two edges of the rim. We join the new vertices in the order of these edges to form a cycle, and we call it the \textbf{outer cycle}. All faces inside it are triangles, and each of its vertices has degree four, see Figure~\ref{fig:outer}a), where~$n=5$. If we add a vertex~$z$ outside that is adjacent to the whole outer cycle, then these degrees become five, see Figure~\ref{fig:outer}b), and only the degree of~$z$ can have another remainder. We obtain a simple plane triangulation on~$(n+1)+n+1=2n+2$ vertices. This number is divisible by six, because~$n$ is two modulo three. For other numbers of vertices, we join several outer cycles into one before we add~$z$.
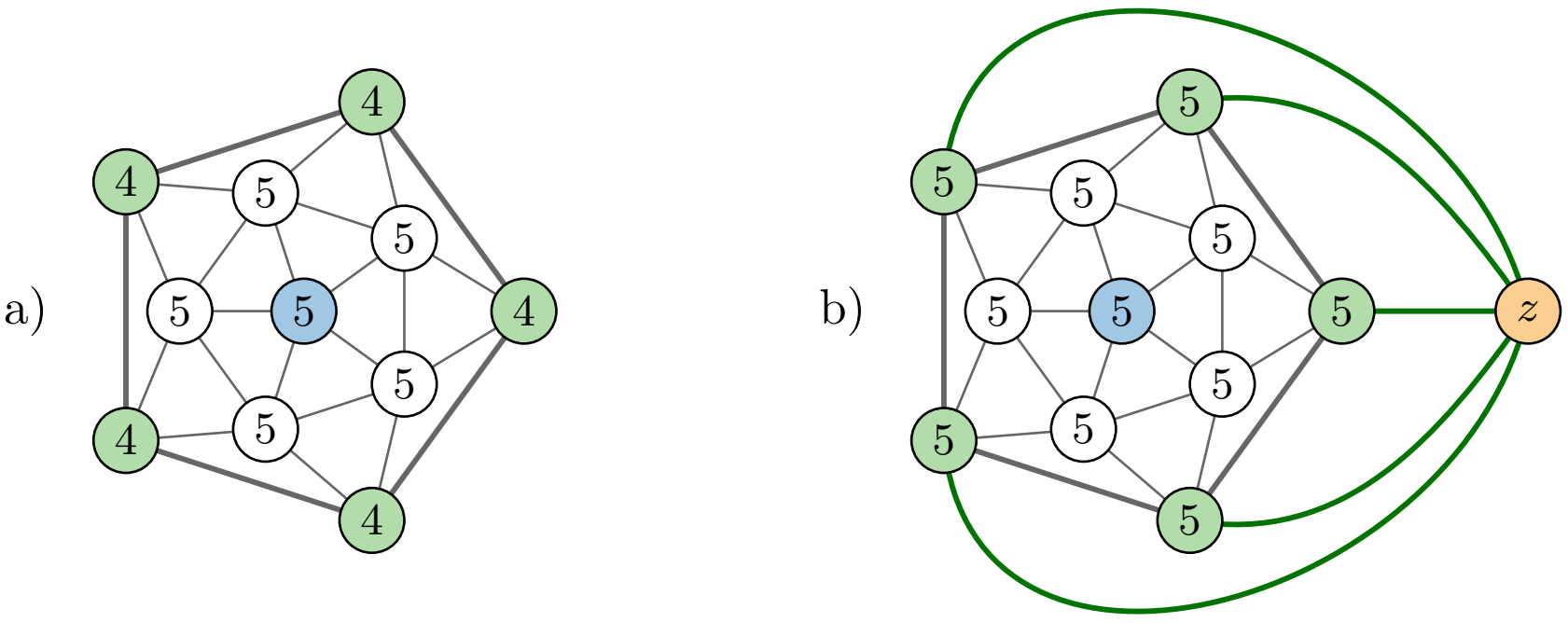
\begin{figure}[!ht]
\centering
\begin{tikzpicture}[x=8mm,y=8mm]
 \begin{scope}
  \coordinate (c) at (0,0); \foreach \i in {0,...,4} {\coordinate (x\i) at (72*\i+36:1.1); \coordinate (u\i) at (72*\i:1.95);}
  \draw[ed] (x0)--(x1)--(x2)--(x3)--(x4)--(x0); \foreach \i in {0,...,4} \draw[ed] (c)--(x\i);
  \draw[ed] (x4)--(u0)--(x0)--(u1)--(x1)--(u2)--(x2)--(u3)--(x3)--(u4)--(x4);
  \draw[ed,line width=1.1pt] (u0)--(u1)--(u2)--(u3)--(u4)--(u0);
  \node[num,fill=white] at (x0) {5}; \node[num,fill=white] at (x1) {5}; \node[num,fill=white] at (x2) {5}; \node[num,fill=white] at (x3) {5}; \node[num,fill=white] at (x4) {5};
  \node[num,fill=partA] at (c) {5};
  \node[num,fill=partC] at (u0) {4}; \node[num,fill=partC] at (u1) {4}; \node[num,fill=partC] at (u2) {4}; \node[num,fill=partC] at (u3) {4}; \node[num,fill=partC] at (u4) {4};
  \node[subcap,anchor=east] at (-2.1,0) {a)};
 \end{scope}
 \begin{scope}[xshift=58mm]
  \begin{pgfinterruptboundingbox}
  \coordinate (z) at (3.6,0); \foreach \i in {0,...,4} \coordinate (u\i) at (72*\i:1.95);
  \draw[newedge] (u0)--(z) (u1) to[out=10,in=125] (z) (u4) to[out=-10,in=-125] (z) (u2) to[out=85,in=103,looseness=1.3] (z) (u3) to[out=-85,in=-103,looseness=1.3] (z);
  \end{pgfinterruptboundingbox}
  \path (0,-2.75)--(0,2.75);
  \coordinate (c) at (0,0); \foreach \i in {0,...,4} {\coordinate (x\i) at (72*\i+36:1.1); \coordinate (u\i) at (72*\i:1.95);}
  \draw[ed] (x0)--(x1)--(x2)--(x3)--(x4)--(x0); \foreach \i in {0,...,4} \draw[ed] (c)--(x\i);
  \draw[ed] (x4)--(u0)--(x0)--(u1)--(x1)--(u2)--(x2)--(u3)--(x3)--(u4)--(x4);
  \draw[ed,line width=1.1pt] (u0)--(u1)--(u2)--(u3)--(u4)--(u0);
  \node[num,fill=white] at (x0) {5}; \node[num,fill=white] at (x1) {5}; \node[num,fill=white] at (x2) {5}; \node[num,fill=white] at (x3) {5}; \node[num,fill=white] at (x4) {5};
  \node[num,fill=partA] at (c) {5};
  \node[num,fill=partC] at (u0) {5}; \node[num,fill=partC] at (u1) {5}; \node[num,fill=partC] at (u2) {5}; \node[num,fill=partC] at (u3) {5}; \node[num,fill=partC] at (u4) {5};
  \node[num,fill=partB] at (z) {$z$};
  \node[subcap,anchor=east] at (-2.1,0) {b)};
 \end{scope}
\end{tikzpicture}
\caption{A wheel with its outer cycle for~$n=5$, before and after we add~$z$.}\label{fig:outer}
\end{figure}

We draw a second wheel, with a rim of length five, next to the first one, and we also give it an outer cycle. On each of the two outer cycles, we choose one edge. Let~$x$ and~$y$ be the third vertices of the triangles at these edges, see Figure~\ref{fig:join}a), where the chosen edges are dashed. We remove both edges and place two new vertices between the wheels. We join one of them to the upper ends of the two removed edges and the other one to the lower ends, so the two outer cycles become one. Then we add the edge~$xy$ and join both new vertices to~$x$ and~$y$, see Figure~\ref{fig:join}b).
\begin{figure}[!ht]
\centering
\begin{tikzpicture}[x=7mm,y=7mm]
 \begin{scope}
  \coordinate (c) at (-2.6,0); \coordinate (d) at (2.6,0); \coordinate (p) at (0,1.12); \coordinate (s) at (0,-1.12);
  \foreach \i in {0,...,4} {\coordinate (x\i) at ([shift={(72*\i:1.1)}]c); \coordinate (u\i) at ([shift={(72*\i+36:1.9)}]c);
   \coordinate (y\i) at ([shift={(180-72*\i:1.1)}]d); \coordinate (w\i) at ([shift={(144-72*\i:1.9)}]d);}
  \foreach \i in {0,...,4} \draw[ed] (c)--(x\i) (d)--(y\i);
  \draw[ed] (x0)--(x1)--(x2)--(x3)--(x4)--(x0) (y0)--(y1)--(y2)--(y3)--(y4)--(y0);
  \draw[ed] (x0)--(u0)--(x1)--(u1)--(x2)--(u2)--(x3)--(u3)--(x4)--(u4)--(x0) (y0)--(w0)--(y1)--(w1)--(y2)--(w2)--(y3)--(w3)--(y4)--(w4)--(y0);
  \draw[ed,line width=1.1pt] (u0)--(u1)--(u2)--(u3)--(u4) (w0)--(w1)--(w2)--(w3)--(w4);
  \draw[line width=1.1pt,dashed] (u0)--(u4) (w0)--(w4);
  \node[num,fill=white] at (x1) {5}; \node[num,fill=white] at (x2) {5}; \node[num,fill=white] at (x3) {5}; \node[num,fill=white] at (x4) {5}; \node[num,fill=white] at (y1) {5}; \node[num,fill=white] at (y2) {5}; \node[num,fill=white] at (y3) {5}; \node[num,fill=white] at (y4) {5};
  \node[num,fill=partA] at (c) {5}; \node[num,fill=partA] at (d) {5};
  \node[num,fill=partC] at (u0) {4}; \node[num,fill=partC] at (u1) {4}; \node[num,fill=partC] at (u2) {4}; \node[num,fill=partC] at (u3) {4}; \node[num,fill=partC] at (u4) {4};
  \node[num,fill=partC] at (w0) {4}; \node[num,fill=partC] at (w1) {4}; \node[num,fill=partC] at (w2) {4}; \node[num,fill=partC] at (w3) {4}; \node[num,fill=partC] at (w4) {4};
  \foreach \v/\name in {x0/x,y0/y} \node[num,fill=partB] at (\v) {$\name$};
  \node[subcap,anchor=east] at (-4.9,0) {a)};
 \end{scope}
 \begin{scope}[xshift=77mm]
  \coordinate (c) at (-2.6,0); \coordinate (d) at (2.6,0); \coordinate (p) at (0,1.12); \coordinate (s) at (0,-1.12);
  \foreach \i in {0,...,4} {\coordinate (x\i) at ([shift={(72*\i:1.1)}]c); \coordinate (u\i) at ([shift={(72*\i+36:1.9)}]c);
   \coordinate (y\i) at ([shift={(180-72*\i:1.1)}]d); \coordinate (w\i) at ([shift={(144-72*\i:1.9)}]d);}
  \foreach \i in {0,...,4} \draw[ed] (c)--(x\i) (d)--(y\i);
  \draw[ed] (x0)--(x1)--(x2)--(x3)--(x4)--(x0) (y0)--(y1)--(y2)--(y3)--(y4)--(y0);
  \draw[ed] (x0)--(u0)--(x1)--(u1)--(x2)--(u2)--(x3)--(u3)--(x4)--(u4)--(x0) (y0)--(w0)--(y1)--(w1)--(y2)--(w2)--(y3)--(w3)--(y4)--(w4)--(y0);
  \draw[ed,line width=1.1pt] (u0)--(u1)--(u2)--(u3)--(u4) (w0)--(w1)--(w2)--(w3)--(w4);
  \draw[newedge] (u0)--(p)--(w0) (u4)--(s)--(w4) (x0)--(p)--(y0)--(s)--(x0)--(y0);
  \node[num,fill=white] at (x1) {5}; \node[num,fill=white] at (x2) {5}; \node[num,fill=white] at (x3) {5}; \node[num,fill=white] at (x4) {5}; \node[num,fill=white] at (y1) {5}; \node[num,fill=white] at (y2) {5}; \node[num,fill=white] at (y3) {5}; \node[num,fill=white] at (y4) {5};
  \node[num,fill=partA] at (c) {5}; \node[num,fill=partA] at (d) {5};
  \node[num,fill=partC] at (u0) {4}; \node[num,fill=partC] at (u1) {4}; \node[num,fill=partC] at (u2) {4}; \node[num,fill=partC] at (u3) {4}; \node[num,fill=partC] at (u4) {4};
  \node[num,fill=partC] at (w0) {4}; \node[num,fill=partC] at (w1) {4}; \node[num,fill=partC] at (w2) {4}; \node[num,fill=partC] at (w3) {4}; \node[num,fill=partC] at (w4) {4};
  \node[num,fill=partD] at (p) {4}; \node[num,fill=partD] at (s) {4};
  \foreach \v/\name in {x0/x,y0/y} \node[num,fill=partB] at (\v) {$\name$};
  \node[subcap,anchor=east] at (-4.9,0) {b)};
 \end{scope}
 \begin{scope}[xshift=40mm,yshift=-50mm]
  \coordinate (c) at (-2.6,0); \coordinate (d) at (2.6,0); \coordinate (p) at (0,1.12); \coordinate (s) at (0,-1.12);
  \foreach \i in {0,...,4} {\coordinate (x\i) at ([shift={(72*\i:1.1)}]c); \coordinate (u\i) at ([shift={(72*\i+36:1.9)}]c);
   \coordinate (y\i) at ([shift={(180-72*\i:1.1)}]d); \coordinate (w\i) at ([shift={(144-72*\i:1.9)}]d);}
  \foreach \i in {0,...,4} \draw[ed] (c)--(x\i) (d)--(y\i);
  \draw[ed] (x0)--(x1)--(x2)--(x3)--(x4)--(x0) (y0)--(y1)--(y2)--(y3)--(y4)--(y0);
  \draw[ed] (x0)--(u0)--(x1)--(u1)--(x2)--(u2)--(x3)--(u3)--(x4)--(u4)--(x0) (y0)--(w0)--(y1)--(w1)--(y2)--(w2)--(y3)--(w3)--(y4)--(w4)--(y0);
  \draw[ed,line width=1.1pt] (u0)--(u1)--(u2)--(u3)--(u4) (w0)--(w1)--(w2)--(w3)--(w4);
  \draw[ed] (x0)--(p)--(y0)--(s)--(x0)--(y0); \draw[ed,line width=1.1pt] (u0)--(p)--(w0) (u4)--(s)--(w4);
  \begin{pgfinterruptboundingbox}
  \coordinate (z) at (0,3.4);
  \draw[newedge] (p)--(z) (u0)--(z) (w0)--(z) (u1)--(z) (w1)--(z) (u2) to[out=95,in=187] (z) (w2) to[out=85,in=-7] (z)
   (u3) to[out=190,in=-90] (-5.2,0) to[out=90,in=173] (z) (w3) to[out=-10,in=-90] (5.2,0) to[out=90,in=7] (z)
   (u4) to[out=-110,in=0] (-3.2,-2.55) to[out=180,in=-90] (-5.8,0) to[out=90,in=156] (z) (w4) to[out=-70,in=180] (3.2,-2.55) to[out=0,in=-90] (5.8,0) to[out=90,in=24] (z)
   (s) to[out=-105,in=0] (-3.2,-3.05) to[out=180,in=-90] (-6.4,0) to[out=90,in=138] (z);
  \end{pgfinterruptboundingbox}
  \path (-6.5,-3.15) (5.9,4.2);
  \node[num,fill=white] at (x1) {5}; \node[num,fill=white] at (x2) {5}; \node[num,fill=white] at (x3) {5}; \node[num,fill=white] at (x4) {5}; \node[num,fill=white] at (y1) {5}; \node[num,fill=white] at (y2) {5}; \node[num,fill=white] at (y3) {5}; \node[num,fill=white] at (y4) {5};
  \node[num,fill=partA] at (c) {5}; \node[num,fill=partA] at (d) {5};
  \node[num,fill=partC] at (u0) {5}; \node[num,fill=partC] at (u1) {5}; \node[num,fill=partC] at (u2) {5}; \node[num,fill=partC] at (u3) {5}; \node[num,fill=partC] at (u4) {5};
  \node[num,fill=partC] at (w0) {5}; \node[num,fill=partC] at (w1) {5}; \node[num,fill=partC] at (w2) {5}; \node[num,fill=partC] at (w3) {5}; \node[num,fill=partC] at (w4) {5};
  \node[num,fill=partD] at (p) {5}; \node[num,fill=partD] at (s) {5};
  \foreach \v/\name in {x0/x,y0/y} \node[num,fill=partB] at (\v) {$\name$};
  \node[num,fill=partB] at (z) {$z$};
  \node[subcap,anchor=east] at (-6.7,0) {c)};
 \end{scope}
\end{tikzpicture}
\caption{Two outer cycles, the cycle after we join them, and the triangulation with~$z$.}\label{fig:join}
\end{figure}
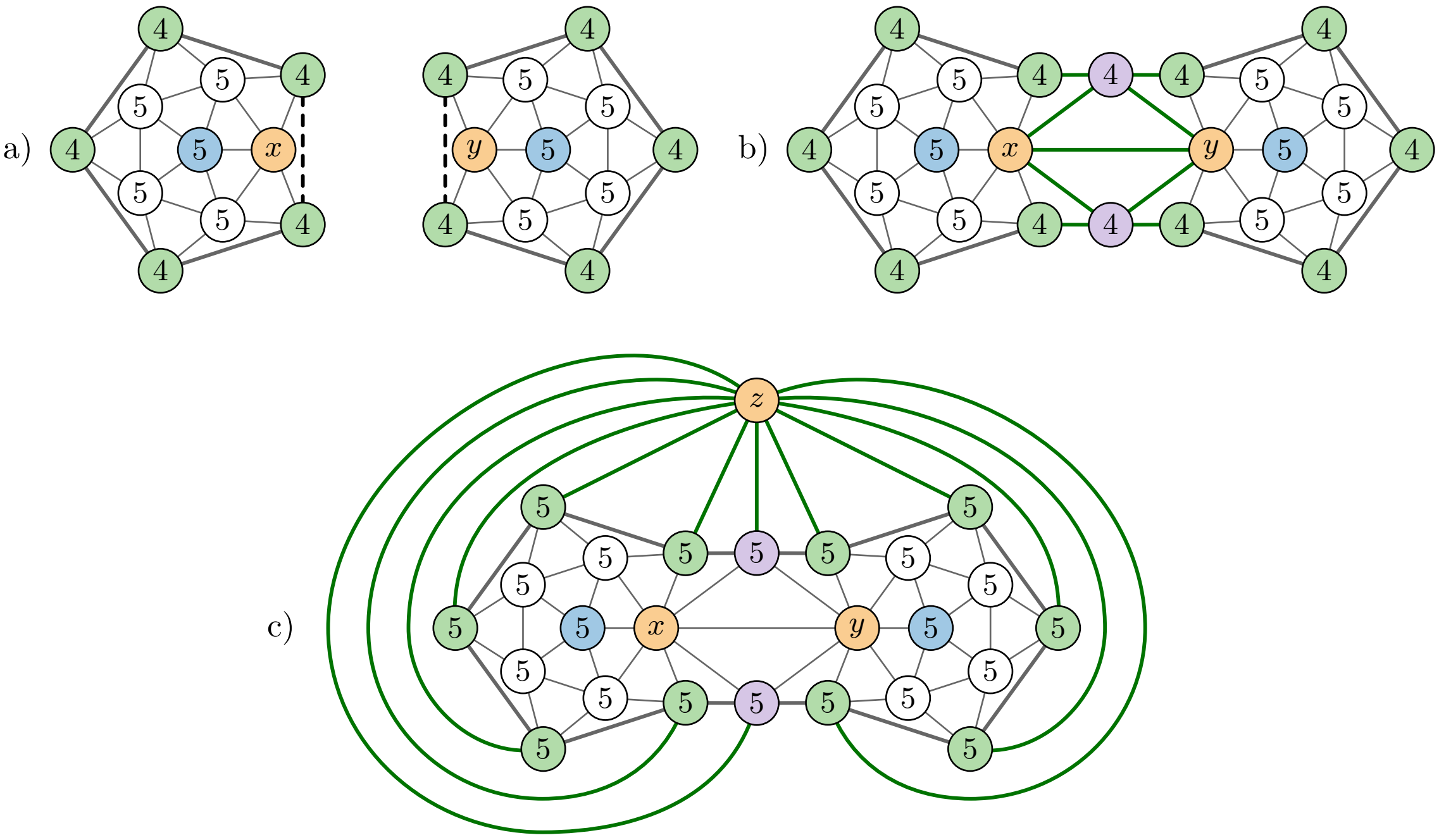

All faces inside the new outer cycle are triangles again, and each of them has a vertex that does not lie on this cycle. The vertices of the new outer cycle have degree four. Indeed, each end of a removed edge has lost one neighbor and gained one, and each of the two new vertices has four neighbors. Among all other vertices, only~$x$ and~$y$ have new neighbors. Each of them has gained three, so its degree is still two modulo three. We can therefore repeat this step with the new outer cycle and one more wheel with a rim of length five. At the end, we add~$z$ outside and join it to the whole outer cycle, so the vertices of this cycle now have degree five, see Figure~\ref{fig:join}c). Then~$\deg_T(v)-2$ is divisible by~$r-2=3$ for every vertex~$v$ except possibly~$z$, as required.

It remains to count the vertices. Each additional wheel gives us~$6+5+2=13$ vertices, six in the wheel, five on its outer cycle, and two between the wheels. With~$b$ additional wheels, we therefore have~$2n+2+13b$ vertices. For~$q\ge72$, we write~$q=6k+b$ with~$0\le b\le5$, so~$k\ge12$. We choose~$n=3k-1-6b$. This number is two modulo three, and it is at least~$35-30=5$. We then have~$2(3k-1-6b)+2+13b=6k+b=q$ vertices. This means that the lemma also holds for~$r=5$ and all~$q\ge72$.
\end{proof}

We now turn to~$r=6$. If~$q\ge8$, then by Theorem~\ref{thm:sums}, at most~$q-4$ vertices have at least six contacts. For odd~$q$, the maximum in Theorem~\ref{thm:counts} is~$q-5$, so we have to exclude that~$q-4$ vertices have at least six contacts. For degrees, this is known~\cite{GrunbaumMotzkin1963}, and we will use this result for contacts. To do this, we need a graph on~$q$ vertices, but the triangulation from Lemma~\ref{lem:contract} can have more. The following lemma describes the vertices that we can delete.

\begin{lemma}\label{lem:exact}
Let~$H$ be a simple plane triangulation with a connected partition into~$q\ge8$ parts, and let~$X$ be a set of~$q-4$ vertices of~$H$ with at least six contacts. If each vertex of~$V(H)\setminus X$ is a part on its own and has at least two contacts, then the following three properties hold.
\begin{enumerate}[label=\alph*),leftmargin=2em,itemsep=2pt,topsep=3pt]
\item Each vertex of~$X$ has exactly six neighbors outside its part, and they all lie in different parts.
\item No two vertices of~$V(H)\setminus X$ are adjacent.
\item Exactly four vertices of~$V(H)\setminus X$ have degree three, and all others in this set have degree four and exactly two contacts.
\end{enumerate}
\end{lemma}
\begin{proof}
Let~$m=q-4$ be the number of vertices in~$X$. We first prove~a) and~b) and compute the sum of the degrees of the vertices in~$V(H)\setminus X$. Then we show that each of these degrees is at most four, and at the end, we count the vertices of degree three.

Since each vertex of~$X$ has at least six contacts and~$m\ge4$, we obtain
\begin{equation*}
 6m\le k_H(X)\overset{\text{Lemma~\ref{lem:edges}}}{\le}3m+3q-12=6m\,.
\end{equation*}
Therefore, each vertex of~$X$ has exactly six contacts, and we have~$k_H(X)=3m+3q-12$. By Lemma~\ref{lem:edges}, equality holds in Fact~\ref{fact:degrees}, so all neighbors of a vertex of~$X$ outside its part lie in different parts. Each of them gives one contact, so there are exactly six of them, which proves~a). By Lemma~\ref{lem:edges}, we also know that no two vertices of~$V(H)\setminus X$ are adjacent, which proves~b), and that there are exactly~$2m+4(q-|V(H)\setminus X|)-12$ contacts in the partition of~$H[X]$.

The other contacts of the vertices of~$X$ come from the edges between~$X$ and~$V(H)\setminus X$, one from each edge. By Lemma~\ref{lem:exact}b), which we have just proved, the number of these edges is the sum of the degrees of the vertices of~$V(H)\setminus X$. Since~$q=m+4$, we obtain
\begin{equation}\label{eq:outside}
 \sum_{y\in V(H)\setminus X}\deg_H(y)=6m-(2m+4(q-|V(H)\setminus X|)-12)=4|V(H)\setminus X|-4\,.
\end{equation}

Next, we show that each of these degrees is at most four. We have seen that~$H[X]$ already has as many contacts as Lemma~\ref{lem:total} allows, so one more vertex can add only a few. Let~$y\in V(H)\setminus X$. We add~$y$ with all its edges to~$H[X]$, and~$\{y\}$ becomes a new part. Figure~\ref{fig:newcontacts} shows this step in a small example, where the numbers are the contacts. By Lemma~\ref{lem:exact}b), all neighbors of~$y$ lie in~$X$. Each of them gets one new contact, the contact with the part~$\{y\}$, and~$y$ itself has~$k_y$ contacts. Together, these are~$\deg_H(y)+k_y$ new contacts. The bound in Lemma~\ref{lem:total} grows by~$2+4=6$, two for the new vertex and four for the new part, so at most six contacts can be new. Therefore,
\begin{equation*}
 \deg_H(y)+k_y\overset{\text{Lemma~\ref{lem:total}}}{\le}6\,.
\end{equation*}
By assumption, we have~$k_y\ge2$, so~$\deg_H(y)\le4$. If~$\deg_H(y)=4$, then~$k_y=2$, as in Figure~\ref{fig:newcontacts}b).
\begin{figure}[!ht]
\centering
\begin{tikzpicture}[x=9mm,y=9mm]
 \begin{scope}
  \coordinate (a) at (-1.1,-1.1); \coordinate (b) at (-1.1,1.1); \coordinate (c) at (1.1,1.1); \coordinate (d) at (1.1,-1.1); \coordinate (w) at (2.9,0); \coordinate (y) at (0,0);
  \draw[ed] (b)--(c) (d)--(a) (c)--(w) (d)--(w) (b) to[out=42,in=105] (w) (a) to[out=-42,in=-105] (w); \draw[tree] (a)--(b) (c)--(d);
  \node[num,fill=partA] at (a) {2}; \node[num,fill=partA] at (b) {2}; \node[num,fill=partB] at (c) {2}; \node[num,fill=partB] at (d) {2}; \node[num,fill=partC] at (w) {2};
  \node[subcap,anchor=east] at (-1.6,0) {a)};
 \end{scope}
 \begin{scope}[xshift=62mm]
  \coordinate (a) at (-1.1,-1.1); \coordinate (b) at (-1.1,1.1); \coordinate (c) at (1.1,1.1); \coordinate (d) at (1.1,-1.1); \coordinate (w) at (2.9,0); \coordinate (y) at (0,0);
  \draw[ed] (b)--(c) (d)--(a) (c)--(w) (d)--(w) (b) to[out=42,in=105] (w) (a) to[out=-42,in=-105] (w); \draw[tree] (a)--(b) (c)--(d);
  \draw[newedge] (y)--(a) (y)--(b) (y)--(c) (y)--(d);
  \node[num,fill=partA] at (a) {3}; \node[num,fill=partA] at (b) {3}; \node[num,fill=partB] at (c) {3}; \node[num,fill=partB] at (d) {3}; \node[num,fill=partC] at (w) {2}; \node[num,fill=white] at (y) {2};
  \node[font=\footnotesize] at (0,.52) {$y$};
  \node[subcap,anchor=east] at (-1.6,0) {b)};
 \end{scope}
\end{tikzpicture}
\caption{A graph before and after we add a vertex~$y$ of degree four.}\label{fig:newcontacts}
\end{figure}
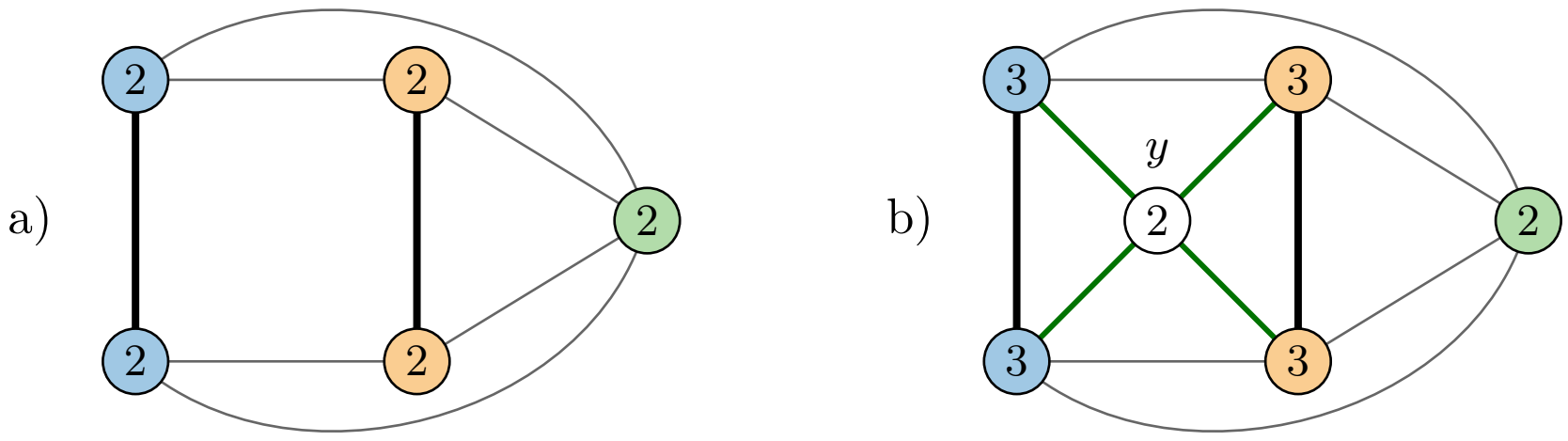

All degrees in~$H$ are at least three, so each vertex of~$V(H)\setminus X$ has degree three or four. If all these degrees were four, then their sum would be~$4|V(H)\setminus X|$. By~\eqref{eq:outside}, the sum is smaller by four, and each vertex of degree three makes it smaller by one. Therefore, exactly four vertices of~$V(H)\setminus X$ have degree three, and all others have degree four and exactly two contacts. This proves~c).
\end{proof}

To exclude that~$q-4$ vertices have at least six contacts, we use the following theorem about degrees. Its authors state it for the dual graphs.

\begin{theorem}[Gr\"unbaum and Motzkin~\cite{GrunbaumMotzkin1963}]\label{thm:hexagons}
If a simple plane triangulation on~$q$ vertices has four vertices of degree three and~$q-4$ vertices of degree six, then~$q$ is even.
\end{theorem}

This implies that for odd~$q\ge9$, no planar graph on~$q$ vertices has~$q-4$ vertices of degree at least six. To use this for contacts, we delete the vertices of degree four described in Lemma~\ref{lem:exact}c), so that a graph on~$q$ vertices remains.

\begin{lemma}\label{lem:six}
Let~$G$ be a planar graph with a connected partition into~$q\ge8$ parts. If~$q-4$ vertices of~$G$ have at least six contacts, then there is a planar graph on~$q$ vertices in which~$q-4$ vertices have degree at least six.
\end{lemma}
\begin{proof}
Let~$X$ be a set of~$q-4$ vertices of~$G$ with at least six contacts, and let~$H$ be the triangulation that we obtain from~$G$ by Lemma~\ref{lem:contract}. By this lemma, $H$ and~$X$ satisfy the assumptions of Lemma~\ref{lem:exact}. The triangulation~$H$ contains all vertices of~$X$, but it can have more than~$q$ vertices in total, so we have to delete some vertices of~$V(H)\setminus X$. The proof has two steps. In the first step, we delete all vertices of degree four in~$V(H)\setminus X$. By Lemma~\ref{lem:exact}c), exactly four vertices of this set remain, so the new graph has~$q$ vertices. In place of each deleted vertex, we add one new edge, and we check that these edges are all different. In the second step, we show that each vertex of~$X$ still has at least six neighbors.

\emph{Step 1.} We delete all vertices of degree four in~$V(H)\setminus X$, see Figure~\ref{fig:diagonal}a). By Lemma~\ref{lem:exact}b), no two deleted vertices are adjacent, so each of them leaves a face with four sides. The vertices of this face lie in two parts, because the deleted vertex had exactly two contacts. Two consecutive vertices lie in one part and the other two in the other part, because otherwise, some vertex of the face would have two neighbors in the same other part. This is not possible by Lemma~\ref{lem:exact}a).

We walk around each of these faces such that the face is on our right. We denote its vertices in this order by~$v_1,v_2,v_3,v_4$, where~$v_1$ and~$v_2$ lie in one part and~$v_3$ and~$v_4$ in the other. Then we add the diagonal~$v_1v_3$, see Figure~\ref{fig:diagonal}b). If we began at~$v_3$ instead, then we would obtain the same diagonal. Therefore, if two faces gave the same diagonal, then we could begin at the same end~$v_1$ in both of them. In~$H$, the only neighbor of~$v_3$ in the part of~$v_1$ was~$v_2$, by Lemma~\ref{lem:exact}a). Therefore, $v_1$ and~$v_3$ were not adjacent, and they determine~$v_2$. They also determine the face, because only one face is on our right when we walk from~$v_1$ to~$v_2$. This means that different faces give different new edges.
\begin{figure}[!ht]
\centering
\begin{tikzpicture}[x=9mm,y=9mm]
 \begin{scope}
  \coordinate (v1) at (0,0); \coordinate (v2) at (0,2.4); \coordinate (v3) at (2.4,2.4); \coordinate (v4) at (2.4,0);
  \draw[ed] (v2)--(v3) (v4)--(v1) (1.2,1.2)--(v1) (1.2,1.2)--(v2) (1.2,1.2)--(v3) (1.2,1.2)--(v4); \draw[tree] (v1)--(v2) (v3)--(v4);
  \node[num,fill=partA] at (v1) {$v_1$}; \node[num,fill=partA] at (v2) {$v_2$}; \node[num,fill=partB] at (v3) {$v_3$}; \node[num,fill=partB] at (v4) {$v_4$};
  \node[num] at (1.2,1.2) {$y$};
  \node[subcap,anchor=east] at (-.4,1.2) {a)};
 \end{scope}
 \begin{scope}[xshift=41mm]
  \coordinate (v1) at (0,0); \coordinate (v2) at (0,2.4); \coordinate (v3) at (2.4,2.4); \coordinate (v4) at (2.4,0);
  \draw[ed] (v2)--(v3) (v4)--(v1); \draw[tree] (v1)--(v2) (v3)--(v4); \draw[newedge] (v1)--(v3);
  \draw[->,line width=.8pt] (.32,.85)--(.32,1.55); \draw[->,line width=.8pt] (.85,2.08)--(1.55,2.08); \draw[->,line width=.8pt] (2.08,1.55)--(2.08,.85); \draw[->,line width=.8pt] (1.55,.32)--(.85,.32);
  \node[num,fill=partA] at (v1) {$v_1$}; \node[num,fill=partA] at (v2) {$v_2$}; \node[num,fill=partB] at (v3) {$v_3$}; \node[num,fill=partB] at (v4) {$v_4$};
  \node[subcap,anchor=east] at (-.4,1.2) {b)};
 \end{scope}
 \begin{scope}[xshift=82mm]
  \coordinate (l1) at (0,0); \coordinate (l2) at (0,2.4); \coordinate (u) at (2.4,0); \coordinate (x) at (2.4,2.4); \coordinate (r1) at (4.8,0); \coordinate (r2) at (4.8,2.4);
  \draw[ed] (l1)--(u)--(r1) (l2)--(x)--(r2); \draw[tree] (l1)--(l2) (u)--(x) (r1)--(r2); \draw[newedge] (x)--(l1) (u)--(r2);
  \draw[->,line width=.8pt] (2.72,.85)--(2.72,1.55); \draw[->,line width=.8pt] (2.08,1.55)--(2.08,.85);
  \node[num,fill=partA] at (u) {$u$}; \node[num,fill=partA] at (x) {$x$};
  \foreach \v in {r1,r2} \node[num,fill=partB] at (\v) {};
  \foreach \v in {l1,l2} \node[num,fill=partC] at (\v) {};
  \node[subcap,anchor=east] at (-.4,1.2) {c)};
 \end{scope}
\end{tikzpicture}
\caption{A vertex of degree four, the diagonal after we delete it, and two faces at the edge~$ux$.}\label{fig:diagonal}
\end{figure}
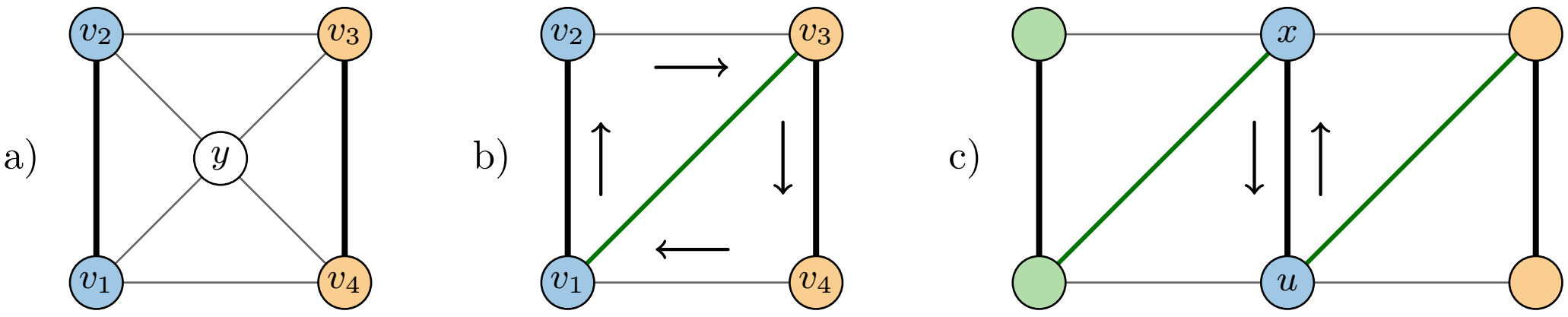

\emph{Step 2.} It remains to show that each vertex~$x\in X$ still has at least six neighbors. In~$H$, it had six neighbors outside its part by Lemma~\ref{lem:exact}a), so it is enough to show that it loses at most as many neighbors as it has in its own part. Each deleted neighbor of~$x$ leaves a face, and exactly one of the two vertices next to~$x$ on this face lies in the part of~$x$. Let~$u$ be this vertex. When we walk around the face, we go along the edge between them either from~$x$ to~$u$ or from~$u$ to~$x$. In the first case, $x$~is~$v_1$ or~$v_3$, and the diagonal replaces the deleted neighbor, see the left face in Figure~\ref{fig:diagonal}c). Therefore, $x$~loses a neighbor only in the second case, as in the right face. The face is then on our right when we go from~$u$ to~$x$, and there is only one such face for each~$u$. This means that~$x$ loses at most as many neighbors as it has in its own part, and its degree is still at least six. The new graph is planar and has~$q$ vertices, so this proves the lemma.
\end{proof}

We can now prove Theorem~\ref{thm:counts}.

\begin{again}{\ref{thm:counts}}
Let~$r\ge3$ be a fixed integer. For all sufficiently large~$q$, the maximum number of vertices with at least~$r$ contacts in a planar graph with a connected partition into~$q$ parts is
\begin{equation*}\tag{\ref{eq:values}}
 \begin{cases}
  \lfloor(4q-12)/(r-2)\rfloor & \text{if }r\le5\,,\\
  2\lfloor q/2\rfloor-4 & \text{if }r=6\,,\\
  \lfloor(3q-12)/(r-3)\rfloor & \text{if }7\le r\le10\,,\\
  \lfloor(3q-18)/8\rfloor & \text{if }r=11\,,\\
  \lfloor(2q-16)/(r-6)\rfloor & \text{if }r\ge12\,.
 \end{cases}
\end{equation*}
\end{again}
\begin{proof}
Let~$m$ be the number of vertices with at least~$r$ contacts in a planar graph with a connected partition into~$q$ parts. We have to show that~$m$ is at most the number in~\eqref{eq:values} and that some graph reaches this number. To bound~$m$, we use Theorem~\ref{thm:sums} and, for~$r=11$, also Lemma~\ref{lem:edges}. This lemma requires~$m\ge4$. If~$m\le3$, then~$m$ is smaller than the number in~\eqref{eq:values}, because for large~$q$, this number is at least four. We can therefore assume that~$m\ge4$. The contacts of these~$m$ vertices add up to at least~$rm$, and from Theorem~\ref{thm:sums} we obtain
\begin{equation}\label{eq:allowed}
 rm\le\min\{2m+4q-12,\;3m+3q-12,\;6m+2q-16\}\,.
\end{equation}

We now consider the five cases in~\eqref{eq:values}. For~$r\ge6$, the numbers in~\eqref{eq:values} are the known maximum numbers for degrees~\cite{GriggsLin1995,GrunbaumMotzkin1963,WestWill1993}. If the parts are single vertices, then contacts are degrees, so these numbers are reached. In Cases~2 to~5, it is therefore enough to show that~$m$ is at most the number in~\eqref{eq:values}. For each case, we write in parentheses the values of~$r$ and the bound for~$m$ that we prove.

\emph{Case 1} ($r\le5$ and~$m\le\lfloor(4q-12)/(r-2)\rfloor$). The minimum in~\eqref{eq:allowed} is at most~$2m+4q-12$, so we have~$rm\le2m+4q-12$. We subtract~$2m$ from both sides and obtain~$(r-2)m\le4q-12$. Now we divide by~$r-2$, which is positive because~$r\ge3$. Since~$m$ is an integer, this gives~$m\le\lfloor(4q-12)/(r-2)\rfloor$. It remains to show that this number is reached. Let~$T$ be a triangulation as in Lemma~\ref{lem:triangulations}. By Lemma~\ref{lem:split} for~$T$, there is a planar graph with a connected partition into~$q$ parts in which at least~$\lfloor(4q-12)/(r-2)\rfloor$ vertices have at least~$r$ contacts.

\emph{Case 2} ($r=6$ and~$m\le2\lfloor q/2\rfloor-4$). By~\eqref{eq:allowed}, we have~$6m\le3m+3q-12$, so~$3m\le3q-12$ and~$m\le q-4$. If~$q$ is even, then~$2\lfloor q/2\rfloor-4=q-4$, so this is the bound that we need. If~$q$ is odd, then~$2\lfloor q/2\rfloor-4=q-5$, so we also have to exclude~$m=q-4$. In this case, by Lemma~\ref{lem:six}, there would be a planar graph on~$q$ vertices in which~$q-4$ vertices have degree at least six. We add edges to this graph until it is a simple plane triangulation. Then~$q-4$ vertices have degree at least six, and the other four have degree at least three, so the sum of all degrees is at least~$6(q-4)+4\cdot3=6q-12$. On the other hand, a triangulation on~$q$ vertices has~$3q-6$ edges, so this sum is equal to~$6q-12$. None of the degrees can therefore be larger, which means that~$q-4$ vertices have degree exactly six and the other four have degree exactly three. By Theorem~\ref{thm:hexagons}, this is not possible for odd~$q$, so~$m\le q-5$.

\emph{Case 3} ($7\le r\le10$ and~$m\le\lfloor(3q-12)/(r-3)\rfloor$). The minimum in~\eqref{eq:allowed} is at most~$3m+3q-12$, so we have~$rm\le3m+3q-12$. As in Case~1, we obtain~$(r-3)m\le3q-12$, and the bound follows because~$m$ is an integer.

\emph{Case 4} ($r=11$ and~$m\le\lfloor(3q-18)/8\rfloor$). Let~$X$ be the set of the~$m$ vertices with at least eleven contacts. Let~$H$ be the triangulation from Lemma~\ref{lem:contract}, and let~$Y=V(H)\setminus X$. Then
\begin{equation*}
 11m\overset{\text{Lemma~\ref{lem:contract}}}{\le}k_H(X)\overset{\text{Lemma~\ref{lem:edges}}}{\le}3m+3q-12-|E(H[Y])|\,.
\end{equation*}
It is therefore enough to show that~$H[Y]$ has at least six edges, because then~$8m\le3q-18$.

To find these edges, we let each vertex of~$X$ mark at least six edges of~$H$ such that no edge is marked more than twice. Since~$H[X]$ is planar, it has too few edges for all these marks, so the other marks are on edges of~$H[Y]$.

Each vertex~$x\in X$ marks the following edges. First, it marks all edges from~$x$ to other vertices of~$X$. Second, for each face at~$x$ whose two other vertices lie in~$Y$, it marks the edge between these two vertices. Figure~\ref{fig:marks}a) shows an example, where the vertices of~$X$ are blue and the vertices of~$Y$ are white. In this way, each face at~$x$ has an edge that~$x$ has marked. Since~$x$ has at least eleven contacts, it has at least eleven neighbors, and there are at least eleven faces at~$x$. Each edge lies on only two faces, so~$x$ marks at least six different edges.
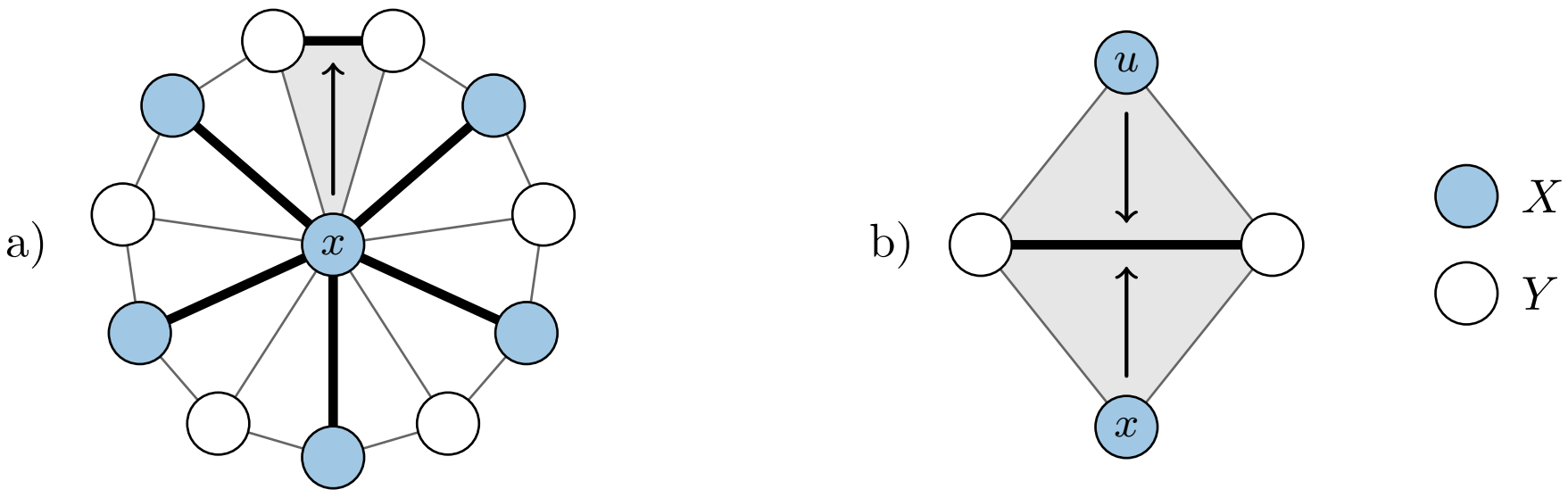
\begin{figure}[!ht]
\centering
\begin{tikzpicture}[x=9mm,y=9mm]
 \begin{scope}
  \coordinate (x) at (0,0); \foreach \i in {0,...,10} \coordinate (u\i) at ({90+(\i-9.5)*360/11}:1.75);
  \fill[black!10] (x)--(u9)--(u10)--cycle;
  \draw[ed] (u0)--(u1)--(u2)--(u3)--(u4)--(u5)--(u6)--(u7)--(u8)--(u9) (u10)--(u0); \foreach \i in {1,3,5,7,9,10} \draw[ed] (x)--(u\i);
  \foreach \i in {0,2,4,6,8} \draw[draw=black,line width=2pt] (x)--(u\i); \draw[draw=black,line width=2pt] (u9)--(u10); \draw[->,line width=.8pt] (0,.42)--(0,1.5);
  \foreach \i in {1,3,5,7,9,10} \node[num] at (u\i) {}; \foreach \i in {0,2,4,6,8} \node[num,fill=partA] at (u\i) {}; \node[num,fill=partA] at (x) {$x$};
  \node[subcap,anchor=east] at (-2.2,0) {a)};
 \end{scope}
 \begin{scope}[xshift=48mm]
  \coordinate (a) at (0,0); \coordinate (b) at (2.4,0); \coordinate (x) at (1.2,-1.5); \coordinate (u) at (1.2,1.5);
  \fill[black!10] (x)--(b)--(u)--(a)--cycle; \draw[ed] (x)--(b)--(u)--(a)--cycle; \draw[draw=black,line width=2pt] (a)--(b);
  \draw[->,line width=.8pt] (1.2,-1.08)--(1.2,-.18); \draw[->,line width=.8pt] (1.2,1.08)--(1.2,.18);
  \node[num] at (a) {}; \node[num] at (b) {}; \node[num,fill=partA] at (x) {$x$}; \node[num,fill=partA] at (u) {$u$};
  \node[subcap,anchor=east] at (-.4,0) {b)};
  \node[num,fill=partA] at (4,.4) {}; \node[font=\small,anchor=west] at (4.3,.4) {$X$}; \node[num] at (4,-.4) {}; \node[font=\small,anchor=west] at (4.3,-.4) {$Y$};
 \end{scope}
\end{tikzpicture}
\caption{The six edges that~$x$ marks, and an edge that is marked by~$x$ and by~$u$.}\label{fig:marks}
\end{figure}

An edge of~$H[X]$ can be marked only by its two ends, and an edge of~$H[Y]$ only by the third vertices of its two faces, see Figure~\ref{fig:marks}b). The planar graph~$H[X]$ has at most~$3m-6$ edges, and we obtain
\begin{equation*}
 6m\le2|E(H[X])|+2|E(H[Y])|\le6m-12+2|E(H[Y])|\,.
\end{equation*}
Therefore, $H[Y]$ has at least six edges, and we obtain~$m\le\lfloor(3q-18)/8\rfloor$.

\emph{Case 5} ($r\ge12$ and~$m\le\lfloor(2q-16)/(r-6)\rfloor$). The minimum in~\eqref{eq:allowed} is at most~$6m+2q-16$, so we have~$rm\le6m+2q-16$. As in Case~1, we obtain~$(r-6)m\le2q-16$, and the bound follows because~$m$ is an integer. This completes the proof.
\end{proof}

\section{Classes closed under taking minors}\label{sec:closed}

In this section, we consider any class of graphs that is closed under taking minors. We want to know which number~$s$ can replace two as the coefficient of~$m$ in the bound~$2m+4q-12$ from Theorem~\ref{thm:sums}. We first prove Theorem~\ref{thm:closed}, which gives a condition on~$s$ that is easy to check. Then we use this condition to find the smallest~$s$ for planar graphs and for graphs without a~$K_t$ minor.

\begin{figure}[!ht]
\centering
\begin{tikzpicture}[x=9mm,y=9mm]
 \begin{scope}
  \foreach \i in {0,...,4} \coordinate (v\i) at (\i,0);
  \coordinate (x0) at (0.7,1.9); \coordinate (x1) at (2,1.9); \coordinate (x2) at (3.3,1.9);
  \foreach \j in {0,...,2} \foreach \i in {0,...,4} \draw[ed] (x\j)--(v\i);
  \foreach \i in {0,...,4} \node[num] at (v\i) {}; \foreach \j in {0,...,2} \node[num,fill=partB] at (x\j) {};
  \node[anchor=west] at (4.35,1.9) {$s+2$}; \node[anchor=west] at (4.35,0) {$n$}; \node[subcap,anchor=east] at (-.4,.95) {a)};
 \end{scope}
 \begin{scope}[xshift=64mm]
  \foreach \i in {0,...,4} \coordinate (v\i) at (\i,0);
  \coordinate (x0) at (1.2,1.9); \coordinate (x1) at (2.8,1.9);
  \foreach \j in {0,...,1} \foreach \i in {0,...,4} \draw[ed] (x\j)--(v\i); \draw[tree] (v0)--(v1)--(v2)--(v3)--(v4);
  \foreach \i in {0,...,4} \node[num] at (v\i) {}; \foreach \j in {0,...,1} \node[num,fill=partB] at (x\j) {};
  \node[anchor=west] at (4.35,1.9) {$I_{s+1}$}; \node[anchor=west] at (4.35,0) {$P_n$}; \node[subcap,anchor=east] at (-.4,.95) {b)};
 \end{scope}
\end{tikzpicture}
\caption{The graphs~$K_{s+2,n}$ and~$I_{s+1}\vee P_n$ for~$s=1$ and~$n=5$.}\label{fig:forbidden}
\end{figure}
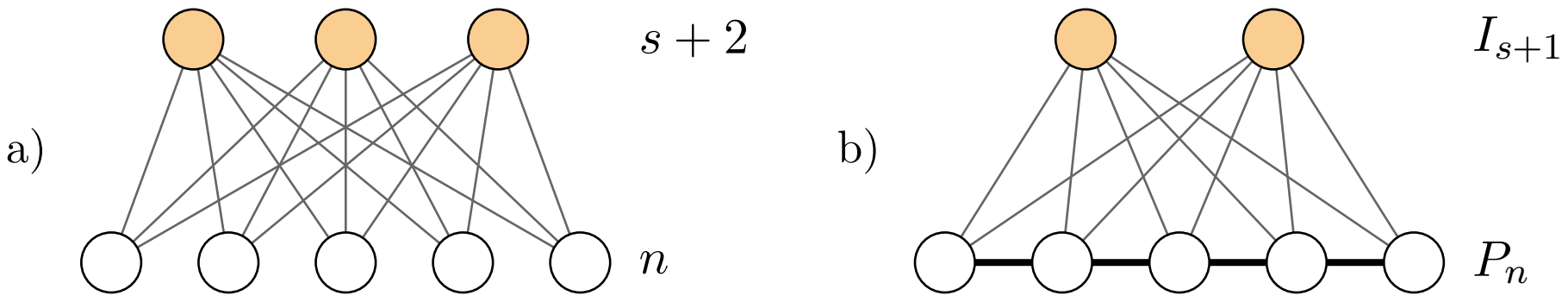

The main part of the proof is to bound the number of contacts by~$sm+cq$ if, for some~$n$, the class~$\mathcal G$ contains neither~$K_{s+2,n}$ nor~$I_{s+1}\vee P_n$. Recall that~$I_{s+1}$ consists of~$s+1$ independent vertices, that~$P_n$ is a path on~$n$ vertices, and that~$I_{s+1}\vee P_n$ also contains all edges between them, see Figure~\ref{fig:forbidden}. We prove this bound for the vertices of each part separately and contract all other parts to vertices. For this, we have to know how many vertices of the chosen part have more than~$s$ contacts.

We use two known results. The first one is a lemma of Liu and Wood, which bounds the number of vertices with many neighbors in a set~$A$. We state it in the form that we need.

\begin{lemma}[Liu and Wood~\cite{LiuWood2019}]\label{lem:liuwood}
Let~$k,t,d\ge1$ be integers. There is a constant~$c'$ with the following property. If a graph~$G$ does not contain~$K_{k,t}$ as a subgraph and every minor of~$G$ has average degree at most~$2d$, then for every set~$A\subseteq V(G)$, at most~$c'|A|$ vertices outside~$A$ have at least~$k$ neighbors in~$A$.
\end{lemma}

The second one is a theorem of Mader. It gives us the number~$d$ for this lemma.

\begin{theorem}[Mader~\cite{Mader1967}]\label{thm:mader}
For every integer~$t\ge1$, there is an integer~$d\ge1$ such that every graph without a~$K_t$ minor has at most~$d$ times as many edges as vertices.
\end{theorem}

We now bound the number of vertices of the chosen part that have more than~$s$ contacts. In the following lemma, $A$~is the set of the new vertices, and~$G-A$ is the chosen part. Campbell et al.~\cite{CampbellEtAl2024} proved a similar lemma for the case that all vertices outside~$A$ have more than~$s$ neighbors in~$A$.

\begin{lemma}\label{lem:outside}
Let~$s\ge0$ and~$n\ge1$ be integers, and let~$\mathcal G$ be a class of graphs that is closed under taking minors and contains neither~$K_{s+2,n}$ nor~$I_{s+1}\vee P_n$. There is a constant~$c'$ such that for every graph~$G\in\mathcal G$ and every set~$A\subseteq V(G)$ for which~$G-A$ is connected, at most~$c'|A|$ vertices outside~$A$ have more than~$s$ neighbors in~$A$.
\end{lemma}
\begin{proof}
We first show that no~$s+1$ vertices of~$A$ have too many common neighbors outside~$A$, because otherwise, $\mathcal G$~would contain~$K_{s+2,n}$ or~$I_{s+1}\vee P_n$. Then we apply Lemma~\ref{lem:liuwood} to bound the number of vertices with at least~$s+1$ neighbors in~$A$.

Let~$k=s+1$, and let~$X$ be the set of all vertices outside~$A$ that have at least~$k$ neighbors in~$A$. We choose an integer~$t>k$ such that every connected graph on~$t$ vertices has a vertex with at least~$n$ neighbors or a path on~$n$ vertices. This is possible, because in a connected graph with neither of them, all vertices have distance less than~$n$ from a fixed vertex, and every vertex has fewer than~$n$ neighbors, so the graph has at most~$n^n$ vertices.

We now show that no~$k$ vertices of~$A$ have~$t$ common neighbors in~$X$. Suppose, for a contradiction, that~$k$ vertices of~$A$ have~$t$ common neighbors in~$X$, and mark these~$t$ vertices. In Figure~\ref{fig:cases}a), the~$k$ chosen vertices of~$A$ are orange, the marked vertices are blue, and all other vertices outside~$A$ are white.

We contract edges until only the marked vertices remain outside~$A$. As long as there are other vertices outside~$A$, one of them is adjacent to a marked vertex, because~$G-A$ is connected. We contract the edge between them into the marked vertex. At the end, the marked vertices form a connected graph on~$t$ vertices, as in Figure~\ref{fig:cases}b), and each of them is still adjacent to the~$k$ chosen vertices of~$A$.

By the choice of~$t$, there is a marked vertex~$u$ with~$n$ marked neighbors or a path on~$n$ marked vertices. The contracted graph and all its subgraphs belong to~$\mathcal G$, because this class is closed under taking minors. In the first case, these~$n$ neighbors are adjacent to~$u$ and to the~$s+1$ chosen vertices, so~$\mathcal G$ contains~$K_{s+2,n}$, see Figure~\ref{fig:cases}c). In the second case, all vertices of the path are adjacent to all~$s+1$ chosen vertices, so~$\mathcal G$ contains~$I_{s+1}\vee P_n$, see Figure~\ref{fig:cases}b). Both cases are impossible, because~$\mathcal G$ contains neither of these graphs. Therefore, no~$k$ vertices of~$A$ have~$t$ common neighbors in~$X$.
\begin{figure}[!ht]
\centering
\begin{tikzpicture}[x=8.4mm,y=9mm]
 \begin{scope}
  \coordinate (a1) at (1,1.9); \coordinate (a2) at (3,1.9); \foreach \i in {0,...,4} \coordinate (z\i) at (\i,0); \foreach \i in {1,...,4} \coordinate (g\i) at (\i-.5,-1.2);
  \foreach \j in {1,2} \foreach \i in {0,...,4} \draw[ed] (a\j)--(z\i); \draw[ed] (z0)--(g1)--(g2)--(g3)--(g4); \draw[wave] (g1)--(z1) (g2)--(z2) (g3)--(z3) (g4)--(z4);
  \foreach \j in {1,2} \node[num,fill=partB] at (a\j) {}; \foreach \i in {0,...,4} \node[num,fill=partA] at (z\i) {}; \foreach \i in {1,...,4} \node[num] at (g\i) {};
  \node[subcap,anchor=east] at (-.4,.95) {a)};
 \end{scope}
 \begin{scope}[xshift=52mm]
  \coordinate (a1) at (1,1.9); \coordinate (a2) at (3,1.9); \foreach \i in {0,...,4} \coordinate (z\i) at (\i,0);
  \foreach \j in {1,2} \foreach \i in {0,...,4} \draw[ed] (a\j)--(z\i); \draw[tree] (z0)--(z1)--(z2)--(z3)--(z4);
  \foreach \j in {1,2} \node[num,fill=partB] at (a\j) {}; \foreach \i in {0,...,4} \node[num,fill=partA] at (z\i) {};
  \node[subcap,anchor=east] at (-.4,.95) {b)};
 \end{scope}
 \begin{scope}[xshift=104mm]
  \coordinate (a1) at (.5,1.9); \coordinate (a2) at (2,1.9); \coordinate (u) at (3.5,1.9); \foreach \i in {0,...,3} \coordinate (z\i) at (\i*1.25+.125,0);
  \foreach \i in {0,...,3} \draw[ed] (a1)--(z\i) (a2)--(z\i); \foreach \i in {0,...,3} \draw[tree] (u)--(z\i);
  \node[num,fill=partB] at (a1) {}; \node[num,fill=partB] at (a2) {}; \node[num,fill=partA] at (u) {$u$}; \foreach \i in {0,...,3} \node[num,fill=partA] at (z\i) {};
  \node[subcap,anchor=east] at (-.4,.95) {c)};
 \end{scope}
\end{tikzpicture}
\caption{The contraction for~$s=1$, and the case where a marked vertex~$u$ has four marked neighbors.}\label{fig:cases}
\end{figure}
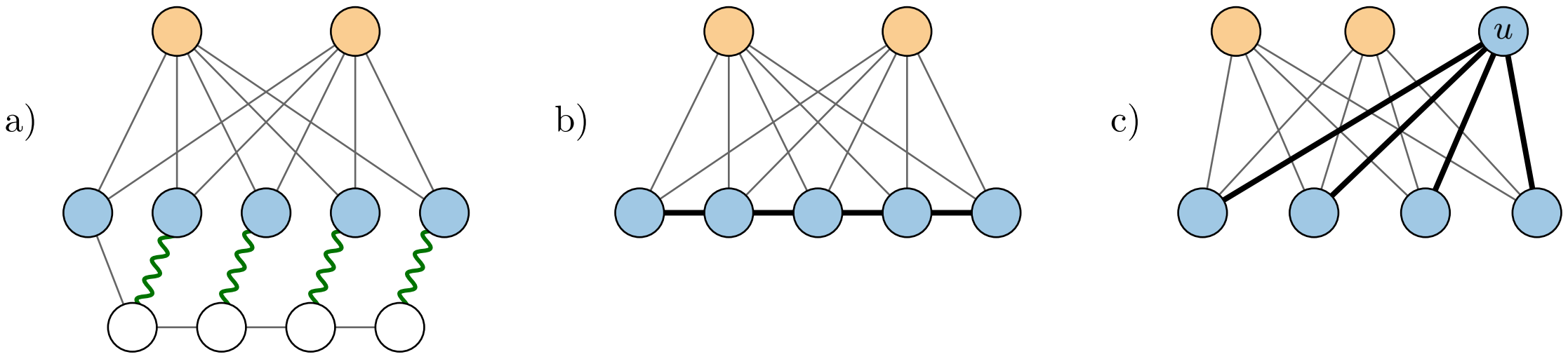

We want to apply Lemma~\ref{lem:liuwood} to a bipartite graph without the subgraph~$K_{k,t}$. We have just shown that the side of~$K_{k,t}$ with~$t$ vertices cannot lie in~$X$. To make sure that it cannot lie in~$A$ either, we keep exactly~$k$ edges to~$A$ for each vertex of~$X$. Let~$B$ be the bipartite graph with the sides~$X$ and~$A$ and only these edges. The vertices of~$X$ have only~$k<t$ neighbors in~$B$, so~$B$ does not contain~$K_{k,t}$ as a subgraph.

Since~$\mathcal G$ does not contain~$K_{s+2,n}$, it does not contain the complete graph on~$s+2+n$ vertices. This complete graph is therefore not a minor of any graph in~$\mathcal G$, and by Theorem~\ref{thm:mader}, there is an integer~$d\ge1$ such that every graph in~$\mathcal G$ has at most~$d$ times as many edges as vertices. In particular, all minors of~$B$ have average degree at most~$2d$. We can therefore apply Lemma~\ref{lem:liuwood} to~$B$ and~$A$ and obtain a constant~$c'$ that depends only on~$k$, $t$, and~$d$. In~$B$, all vertices of~$X$ have~$k$ neighbors in~$A$, so~$|X|\le c'|A|$.
\end{proof}

We can now prove Theorem~\ref{thm:closed}.

\begin{again}{\ref{thm:closed}}
Let~$\mathcal G$ be a class of graphs that is closed under taking minors, and let~$s\ge0$ be an integer. The following three statements are equivalent.
\begin{enumerate}[label=\alph*),leftmargin=2em,itemsep=2pt,topsep=3pt]
\item There is a constant~$c$ such that in every graph from~$\mathcal G$ with a connected partition into~$q$ parts, any~$m$ vertices have at most~$sm+cq$ contacts in total.
\item There is a constant~$c$ such that in every graph from~$\mathcal G$ with a connected partition into~$q$ parts, at most~$cq$ vertices have more than~$s$ contacts.
\item There is an integer~$n\ge1$ such that~$\mathcal G$ contains neither~$K_{s+2,n}$ nor~$I_{s+1}\vee P_n$.
\end{enumerate}
\end{again}
\begin{proof}
We show that a)~implies~b), b)~implies~c), and c)~implies~a).

We first show that a)~implies~b). Let~$X$ be the set of all vertices with more than~$s$ contacts. Each of them has at least~$s+1$ contacts, so by~a), we have~$(s+1)|X|\le\sum_{x\in X}k_x\le s|X|+cq$. This gives~$|X|\le cq$, so b)~holds with the same constant.

Now we show that b)~implies~c). Let~$c$ be the constant from~b), and let~$n\ge1$ be an integer with~$n>c(s+2)$. We divide each of the graphs~$K_{s+2,n}$ and~$I_{s+1}\vee P_n$ into only~$s+2$ connected parts such that at least~$n$ vertices have~$s+1$ contacts. In~$I_{s+1}\vee P_n$, let the path be one part, and let the~$s+1$ other vertices be single parts. In~$K_{s+2,n}$, let one vertex of the side with~$s+2$ vertices and all~$n$ vertices of the other side be one part, and let the~$s+1$ remaining vertices be single parts. In both graphs, $n$~vertices of the large part are adjacent to all~$s+1$ single vertices, so they have~$s+1$ contacts. By~b), a graph from~$\mathcal G$ with~$s+2$ parts has at most~$c(s+2)<n$ such vertices. Therefore, $\mathcal G$ contains neither of the two graphs, and c)~holds.

Finally, we show that c)~implies~a). Let~$n$ be an integer as in~c), so the class~$\mathcal G$ satisfies the assumptions of Lemma~\ref{lem:outside}. Let~$c'$ be the constant from this lemma, and let~$d$ be the constant from its proof, so every graph in~$\mathcal G$ has at most~$d$ times as many edges as vertices. Let~$G\in\mathcal G$ be a graph with a connected partition into~$q$ parts. If we contract every part to a vertex, then we obtain a graph~$Q$ on~$q$ vertices. It is a minor of~$G$, so it belongs to~$\mathcal G$ and has at most~$dq$ edges. We first bound the total number of contacts of all vertices with more than~$s$ contacts. We do this for each part~$P$ separately and obtain a bound that is a constant times~$\deg_Q(P)$, the number of parts adjacent to~$P$. These degrees add up to at most~$2dq$, so all bounds together are at most a constant times~$q$.

Let~$P$ be one of the parts. In~$G$, we now contract only the other parts to vertices and keep only those new vertices that have a neighbor in~$P$. Let~$A$ be their set, so~$|A|=\deg_Q(P)$. The new graph is also a minor of~$G$, so it belongs to~$\mathcal G$. If we remove~$A$ from it, then the connected graph~$G[P]$ remains. Each~$x\in P$ has exactly~$k_x$ neighbors in~$A$, one for each of its contacts. By Lemma~\ref{lem:outside}, at most~$c'|A|$ vertices of~$P$ have more than~$s$ contacts. Their contacts are edges between them and~$A$. These edges form a graph in~$\mathcal G$ on at most~$(c'+1)|A|$ vertices, so there are at most~$d(c'+1)|A|$ of them.

We add these bounds for all parts and obtain
\begin{equation*}
 \sum_{x:\,k_x>s}k_x\le d(c'+1)\sum_{P}\deg_Q(P)=2d(c'+1)|E(Q)|\le2d^2(c'+1)q\,.
\end{equation*}
Among any~$m$ vertices of~$G$, those with at most~$s$ contacts have at most~$sm$ contacts in total, and all others are covered by this bound. This means that a)~holds for~$c=2d^2(c'+1)$.
\end{proof}

Statement~c) of Theorem~\ref{thm:closed} is only about two families of graphs, so we can use it to find the smallest~$s$ for a given class.

\begin{corollary}\label{cor:smallest}
Let~$\mathcal G$ be a class of graphs that is closed under taking minors and does not contain all graphs. There is a smallest~$s$ for which the statements in Theorem~\ref{thm:closed} hold. For planar graphs, it is two, and for graphs without a~$K_t$ minor, where~$t\ge3$, it is~$t-3$.
\end{corollary}
\begin{proof}
By Theorem~\ref{thm:closed}, all three statements in this theorem hold for the same numbers~$s$. It is therefore enough to look at its statement~c), which says that for some~$n$, the class~$\mathcal G$ contains neither~$K_{s+2,n}$ nor~$I_{s+1}\vee P_n$. We first find the smallest~$s$ for planar graphs. Then we show that a smallest~$s$ exists for every class~$\mathcal G$ as in the corollary, and at the end, we find it for graphs without a~$K_t$ minor.

For planar graphs, statement~c) of Theorem~\ref{thm:closed} holds for~$s=2$ and~$n=3$, because~$K_{4,3}$ and~$I_3\vee P_3$ contain~$K_{3,3}$ and are not planar. For~$s=1$, it does not hold, because~$I_2\vee P_n$ is planar for every~$n$, see Figure~\ref{fig:minors}a). For~$s=0$, it does not hold either, because~$I_1\vee P_n$ is a subgraph of~$I_2\vee P_n$ and therefore planar. The smallest~$s$ for planar graphs is therefore two.

Now let~$\mathcal G$ be any class as in the corollary. It does not contain~$K_t$ for some~$t\ge3$, because every graph is a subgraph of a large complete graph. We show that~$K_{t-1,n}$ and~$I_{t-2}\vee P_n$ contain~$K_t$ as a minor if~$n\ge t$. In~$K_{t-1,n}$, we contract~$t-2$ disjoint edges, see Figure~\ref{fig:minors}b). In~$I_{t-2}\vee P_n$, we contract~$t-2$ disjoint edges between the independent vertices and the first~$t-2$ vertices of the path, see Figure~\ref{fig:minors}c). In both cases, the~$t-2$ new vertices are adjacent to each other and to both ends of an edge that is left, which is the thick edge in the figure. Together, these~$t$ vertices form~$K_t$. Therefore, $\mathcal G$ contains neither~$K_{t-1,n}$ nor~$I_{t-2}\vee P_n$. For~$s=t-3$, these are the two graphs in statement~c) of Theorem~\ref{thm:closed}, so this statement holds for~$s=t-3$, and a smallest~$s$ exists.
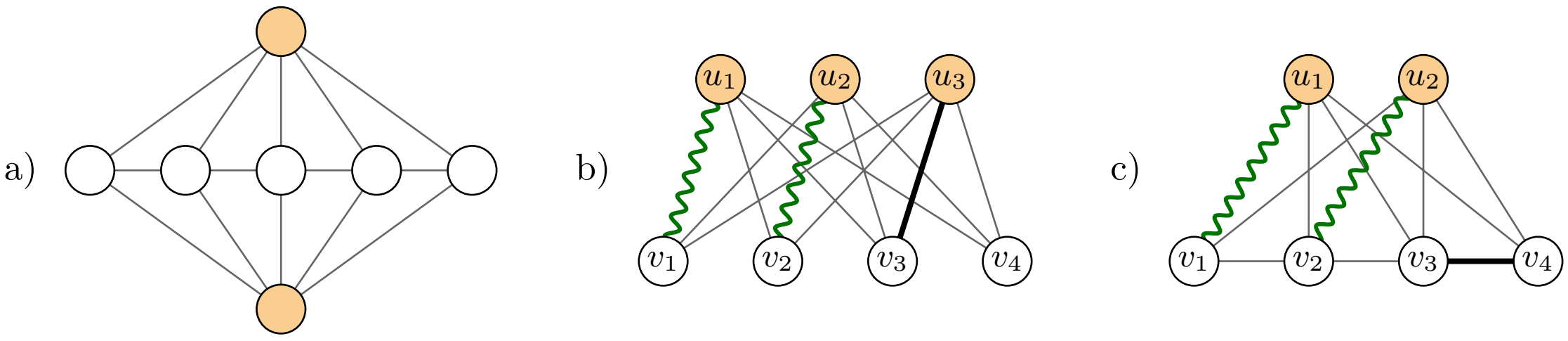
\begin{figure}[!ht]
\centering
\begin{tikzpicture}[x=9mm,y=9mm]
 \begin{scope}
  \foreach \i in {0,...,4} \coordinate (v\i) at (\i,.95); \coordinate (u1) at (2,2.4); \coordinate (u2) at (2,-.5);
  \foreach \i in {0,...,4} \draw[ed] (u1)--(v\i)--(u2); \draw[ed] (v0)--(v1)--(v2)--(v3)--(v4);
  \foreach \i in {0,...,4} \node[num] at (v\i) {}; \foreach \j in {1,2} \node[num,fill=partB] at (u\j) {};
  \node[subcap,anchor=east] at (-.4,.95) {a)};
 \end{scope}
 \begin{scope}[xshift=54mm]
  \foreach \i in {1,...,4} \coordinate (v\i) at (\i*1.2-1.2,0); \foreach \j in {1,2,3} \coordinate (u\j) at (\j*1.2-.6,1.9);
  \draw[ed] (u1)--(v2) (u1)--(v3) (u1)--(v4) (u2)--(v1) (u2)--(v3) (u2)--(v4) (u3)--(v1) (u3)--(v2) (u3)--(v4);
  \draw[wave] (u1)--(v1) (u2)--(v2); \draw[tree] (u3)--(v3);
  \foreach \i in {1,...,4} \node[num] at (v\i) {$v_\i$}; \foreach \j in {1,2,3} \node[num,fill=partB] at (u\j) {$u_\j$};
  \node[subcap,anchor=east] at (-.4,.95) {b)};
 \end{scope}
 \begin{scope}[xshift=104mm]
  \foreach \i in {1,...,4} \coordinate (v\i) at (\i*1.2-1.2,0); \foreach \j in {1,2} \coordinate (u\j) at (\j*1.2,1.9);
  \draw[ed] (u1)--(v2) (u1)--(v3) (u1)--(v4) (u2)--(v1) (u2)--(v3) (u2)--(v4) (v1)--(v2)--(v3);
  \draw[wave] (u1)--(v1) (u2)--(v2); \draw[tree] (v3)--(v4);
  \foreach \i in {1,...,4} \node[num] at (v\i) {$v_\i$}; \foreach \j in {1,2} \node[num,fill=partB] at (u\j) {$u_\j$};
  \node[subcap,anchor=east] at (-.4,.95) {c)};
 \end{scope}
\end{tikzpicture}
\caption{The planar graph~$I_2\vee P_5$, and the contracted edges in~$K_{3,4}$ and in~$I_2\vee P_4$ for~$t=4$.}\label{fig:minors}
\end{figure}

If~$\mathcal G$ is the class of all graphs without a~$K_t$ minor, then a smaller~$s$ is not possible. For~$s<t-3$, the graph~$K_{s+2,n}$ is a subgraph of~$K_{t-2,n}$. It is therefore enough to show that~$K_{t-2,n}$ has no~$K_t$ minor for any~$n$, because then~$\mathcal G$ contains~$K_{s+2,n}$ for every~$n$, and statement~c) of Theorem~\ref{thm:closed} does not hold. A~$K_t$ minor would consist of~$t$ disjoint connected sets of vertices with an edge between any two of them. At least two of these sets would not contain any of the~$t-2$ vertices on the first side. They would lie on the other side, but there are no edges on this side. Therefore, $K_{t-2,n}$ has no~$K_t$ minor, and the smallest~$s$ is~$t-3$.
\end{proof}

\section{Open problems}\label{sec:open}

Theorem~\ref{thm:closed} gives the best coefficient of~$m$ in the bound~$sm+cq$, but not the best constant~$c$. For planar graphs and~$s=2$, this constant is four. By Theorem~\ref{thm:sums}, it is large enough if~$m\ge3$ and~$q\ge3$, and in all other cases, this follows from~$k_x\le q-1$. It cannot be smaller, because the maximum in Theorem~\ref{thm:sums} is~$2m+4q-12$ for all~$m\ge q\ge3$. For other classes, we do not know the answers to the following two questions.
\begin{enumerate}[label=\alph*),leftmargin=2em,itemsep=2pt,topsep=3pt]
\item What is the order of the best constant~$c$ for graphs without a~$K_t$ minor and~$s=t-3$? It is at least of order~$t\sqrt{\log t}$, because the parts can be single vertices and the average degree can be of this order~\cite{Kostochka1984,Thomason1984}. The constant from our proof is much larger.
\item What is the maximum total number of contacts of~$m$ vertices in a graph without a~$K_6$ minor that has a connected partition into~$q$ parts? By Corollary~\ref{cor:smallest}, it is at most~$3m+cq$ for some constant~$c$, and the coefficient three cannot be smaller. For all~$m\ge q\ge4$, it is at least~$3m+5q-20$. To see this, we take an example from Theorem~\ref{thm:sums} for~$m-1$ vertices and~$q-1$ parts and add one new vertex, which is a part on its own and is adjacent to all other vertices.
\end{enumerate}

\subsection*{Formal proofs}

We also proved Theorems~\ref{thm:sums}, \ref{thm:counts}, and~\ref{thm:closed} and Corollaries~\ref{cor:large} and~\ref{cor:smallest} in the proof assistant Lean~4 with its library Mathlib. The formal proofs of all numbered results in this paper, including those that we only cite, are publicly available at \url{https://github.com/wwawrzy/counting-contacts-lean}.

\subsection*{Funding}

This research did not receive any specific grant from funding agencies in the public, commercial, or not-for-profit sectors.

\subsection*{Declaration of generative AI and AI-assisted technologies in the research and in the manuscript preparation process}

We used the following AI tools in this work: OpenAI Codex (GPT-6), GPT-6.3 Astra (OpenAI), GPT-6.2 Sol (OpenAI), and Claude Opus~5.6 (Anthropic).

This paper continues our earlier work~\cite{Wawrzyniak2026v1}. The idea to use contacts for dominating sets, the way to count them, and the bound~$2m+4q-12$ for the parts given by a dominating set, together with its complete proof, are ours and come from that work. The same bound for all connected partitions in Theorem~\ref{thm:sums} is a direct extension of this count. Its proof starts from the same idea, but it is shorter and uses spanning trees of the parts and edge contractions.

The AI tools helped us to shorten the proof from~\cite{Wawrzyniak2026v1}, to notice how this bound is connected with the known results on degrees in planar graphs, which we extend in this paper, and to transfer the problem and its solution to classes closed under taking minors. They proposed Theorem~\ref{thm:closed} and Corollaries~\ref{cor:large} and~\ref{cor:smallest}. With our suggestions, they helped us to prepare the full proofs of the theorems, and they made the first versions of these proofs much shorter. The construction in Lemma~\ref{lem:split}, which they also proposed, builds on our way of counting contacts in~\cite{Wawrzyniak2026v1}. The complete check of our results in Lean~4 was also done with AI tools, which wrote the formal proofs. In addition, we used these tools to search for errors and earlier results, to write programs that checked examples, to draft and edit the text, and to write the Ti\emph{k}Z code of all figures. We suggested how the figures should look. The proofs in this paper do not use the programs.

After using these tools, we reviewed and edited the content as needed, and we take full responsibility for the content of the published article.

\end{document}